\documentclass[11pt]{amsart}
\usepackage[a4paper,margin=27mm]{geometry}
\usepackage{amsmath,amssymb,amsthm}
\usepackage[colorlinks=true,linkcolor=blue,urlcolor=blue,citecolor=blue]{hyperref}
\newtheorem{theorem}{Theorem}[section]
\newtheorem{proposition}[theorem]{Proposition}
\newtheorem{lemma}[theorem]{Lemma}
\newtheorem{corollary}[theorem]{Corollary}
\theoremstyle{definition}
\newtheorem{definition}[theorem]{Definition}
\theoremstyle{remark}
\newtheorem{remark}[theorem]{Remark}
\theoremstyle{plain}
\newcommand{\B}{B}

\newcommand{\Lh}{\mathcal L}
\newcommand{\Pp}{\mathsf P}
\newcommand{\Jj}{\mathcal J}
\newcommand{\Sig}{\Sigma}
\newcommand{\Tau}{\Theta}
\newcommand{\cW}{\mathcal W}

\title[Generic spectral determination of semiclassical Schr\"odinger operators]{Generic spectral determination of\\semiclassical Schr\"odinger operators in dimension two}

\author{Qiaoling Wei}
\address{School of Mathematical Sciences, Capital Normal University, China}
\email{wql03@cnu.edu.cn}
\date{}

\begin{document}

\begin{abstract}
We prove a generic inverse spectral theorem for semiclassical
Schr\"odinger operators in dimension two without any symmetry assumption.
The main result establishes that the first five layers of the quantum
Birkhoff normal form generically determine the full Taylor series of
the potential at a nondegenerate minimum with rationally independent
harmonic frequencies, up to independent reflections in the principal axes.
The genericity condition concerns a finite jet of the potential alone
and holds on a dense $G_\delta$ set of full measure in the corresponding
jet space. Consequently, for real analytic potentials with
a unique global minimum at the origin and compact low sublevel sets,
the low-lying semiclassical spectrum generically determines the
potential on the whole plane up to the axis reflections.
\end{abstract}

\maketitle


\section{Introduction}\label{sec:introduction}

Kac's question \emph{Can one hear the shape of a drum?} asks whether the
eigenfrequencies of a vibrating membrane determine its shape \cite{Kac66}.
It is the most familiar example of the inverse spectral problem: to what
extent does the spectrum of an operator determine the geometric or physical
object that defines it?  As emphasized in Zelditch's survey
\cite{Zel14}, this question has three basic counterparts. For the Dirichlet Laplacian on a bounded planar domain, the unknown is the boundary of the domain.  For the Laplace--Beltrami operator on a closed manifold, the unknown
is the Riemannian metric, up to isometry.  For a semi-classical Schr\"odinger operator , the unknown is the potential.

Zelditch \cite{Zel09} proved spectral determination within a class
of analytic plane domains admitting an isometric involution which reverses a
nondegenerate bouncing-ball orbit. De~Simoi, Kaloshin and Wei
\cite{DSKW17} proved dynamical spectral rigidity for sufficiently smooth
strictly convex domains which have a reflection symmetry and are
close to a circle.
 Hezari and Zelditch \cite{HZ22} proved that an
ellipse of sufficiently small eccentricity is spectrally determined
among all smooth plane domains. For closed negatively curved surfaces,
Otal \cite{Otal90} proved that the marked length spectrum determines
the metric up to isometry.

In this paper we consider the semiclassical Schr\"odinger operator
\[
 P_\hbar=-\frac{\hbar^2}{2}\Delta_y+V_{\mathrm{phys}}(y)
 \quad\text{on }\mathbb R^2.
\]
and ask whether the spectrum of the operator can determine the potential \(V\). 
When the frequencies are rationally independent, the asymptotic
expansions of the eigenvalues  and the quantum
Birkhoff normal form (QBNF) of $P_\hbar$ at the well determine one
another \cite{GPU,CVN08,CdV09}.  This normal form
is a formal series in the harmonic actions and $\hbar^2$. Its term
independent of $\hbar$ is the classical Birkhoff normal form.
The coefficient
of each power of $\hbar^2$ is called a \emph{layer} of the QBNF.  The inverse spectral problem thus
reduces to recovering the Hamiltonian or potential from its QBNF.

In literatures, symmetry plays an important role in inverse spectral problems.  
In dimension one, the role of symmetry already appears in the
classical inverse Sturm--Liouville problem on an interval. The Dirichlet
and Dirichlet--Neumann spectra together determine the potential.
Within the class of potentials symmetric about the midpoint, the
Dirichlet spectrum alone suffices \cite{Borg46,Lev49,Mar52}.
In the semiclassical problem, reconstruction under generic assumptions was
obtained from spectral invariants \cite{Hez09,CdV11,GW12}. At the
level of the QBNF, Colin de Verdi\`ere and Guillemin
\cite[Theorem~1.1]{CdVG} proved that if the cubic coefficient is
nonzero, the first two layers determine the Taylor series up to
reflection, with no symmetry assumed. On the contrary, there exist nonisometric
smooth potentials with the same semiclassical spectral asymptotics
\cite{GH12,West23}. 

In higher dimensions, for potentials even in each principal coordinate, Guillemin and Uribe
\cite{GU} recovered the Taylor series from the classical
Birkhoff normal form alone. By computing wave invariants, Hezari
\cite{Hez09} obtained reconstruction for potentials of
the form
\(
 f(x_1^2,\ldots,x_n^2)+x_n^3g(x_1^2,\ldots,x_n^2).
\)
In dimension two, in the class of $\mathbb Z_2$ symmetric potentials, i.e., $V(x_1,x_2)=V(x_1,-x_2)$.
Guillemin and Uribe \cite{GU11} treated a subclass with an additional
symmetry. When the coefficient
of $x_1^3$ is nonzero, Wang \cite{Wang24,Wang26} recovered the Taylor
series from the first two layers once the sign of this coefficient
and the coefficients of $x_1x_2^{2k}$ for all $k\geq1$ are prescribed.

Recently, in \cite{S}, we showed a complete inverse result for potentials with $\mathbb Z_2$-symmetry without any additional condition. We
proved that the first three layers of the QBNF
suffice generically to determine the Taylor series of a $\mathbb Z_2$-symmetric potential  up to reflection.
 For real analytic
potentials in the same class with a unique global minimum and compact
low sublevel sets, we obtained generic spectral determination on
$\mathbb R^2$ up to reflection.

Without a symmetry assumption, H\'eriveaux and Paul
\cite{HP16} recovered the Taylor series of the
potential using, in addition to the eigenvalues, diagonal matrix
elements of a finite family of observables in the corresponding
eigenstates.

In the present paper we extend the paper \cite{S} to the generic determination of a two-dimensional potential from  the quantum Birkhoff normal form without any symmetry assumption. We show that the first five layers of the QBNF generically determine the Taylor series of a potential, up to independent reflections in the principal axes, for which the ambiguity is unavoidable by the invariance of the QBNF.

\subsection{Statement of the main results}

We first consider real formal potentials $V_{\mathrm{phys}}$ with
vanishing constant and linear terms at the origin. In orthonormal
principal coordinates we assume
\[
 (V_{\mathrm{phys}})_2(y)=\tfrac12(v_1^2y_1^2+v_2^2y_2^2),
 \qquad v_1,v_2>0.
\]
We assume throughout that the frequencies are nonresonant or rationally independent, i.e.,
$v_1/v_2\notin\mathbb Q$.  We fix the frequency pair $v=(v_1,v_2)$ throughout the paper.

The canonical dilation
\[
 y_k=\frac{x_k}{\sqrt{v_k}},\qquad
 \eta_k=\sqrt{v_k}\,p_k,\qquad k=1,2,
\]
transforms the Hamiltonian $\tfrac12|\eta|^2+V_{\mathrm{phys}}(y)$
into
\[
 H_V(x,p)=\tfrac12(v_1p_1^2+v_2p_2^2)+V(x)
         =H_2+\sum_{m\geq3}V_m(x),
\]
where
\[
 V(x)=V_{\mathrm{phys}}\left(\frac{x_1}{\sqrt{v_1}},
                              \frac{x_2}{\sqrt{v_2}}\right),\qquad
 H_2=\tfrac12(v_1\Omega_1+v_2\Omega_2),\qquad
 \Omega_k=x_k^2+p_k^2.
\]
We use $V$ for the normalized potential and $V_m$ for its homogeneous
term of degree $m$. When $V$ is a function, $P_\hbar^V=-\frac{\hbar^2}{2}\Delta_y+V_{\mathrm{phys}}(y)$ denotes the
physical Schr\"odinger operator with potential
$V_{\mathrm{phys}}(y)=V(\sqrt{v_1}y_1,\sqrt{v_2}y_2)$.

By Theorem~\ref{prop:normalization-recursion}, a formal Moyal
automorphism takes $H_V$ to its unique QBNF
\[
 \B(V)=H_2+\sum_{r\geq0}\hbar^{2r}B^{[2r]}(V),\qquad
 B^{[2r]}(V)=\sum B_{2N}^{[2r]}(V).
\]
Here we assign degree one to $x_k,p_k$ and degree two to $\hbar$.
The term of Weyl degree $2N$ in $\hbar^{2r}B^{[2r]}(V)$ is
$\hbar^{2r}B_{2N}^{[2r]}(V)$, where
\[
 B_{2N}^{[2r]}(V)
  =\sum_{i=0}^{N-2r}b_{N,i}^{[2r]}(V)\,\Omega_1^{N-2r-i}\Omega_2^i .
\]

Let $\mathcal V_v$ be the space of real formal potentials with fixed nonresonant frequency pair $v$.
\[
 V=V_2+\sum_{m\geq3}V_m,\qquad
 V_2=\tfrac12(v_1x_1^2+v_2x_2^2),\qquad
 V_m(x)=\sum_{i+k=m}a_{i,k}x_1^ix_2^k .
\]
The labeling of the frequencies fixes the principal axes but leaves
their orientations free.  Let $\mathcal R=\{\pm 1\}^2$ denotes the set of reflection symmetries. For $g=(g_1,g_2)\in\mathcal R$,
write $(V\circ g)(x)=V(g_1x_1,g_2x_2)$. 
By Proposition~\ref{prop:reflection-invariance}, the QBNF is invariant under the group action of $\mathcal R$, that is,
\[
 \B(V\circ g)=\B(V)\qquad(g\in\mathcal R).
\] This provides a necessary obstruction to recovery of $V$ from $\B(V)$.

We endow $\mathcal V_v$ with the topology of coefficientwise
convergence. A property is called \emph{generic} if it holds on a
dense $G_\delta$ subset of the space under consideration. For $m\geq2$,
let $J_{m,v}$ be the finite-dimensional affine space of jets
\(
 j^mV=(V_2,V_3,\ldots,V_m)
\)
with $V_2$ fixed by $v$. We use Lebesgue measure in the coordinates
$a_{i,k}$ with $3\leq i+k\leq m$.

Our main theorem is stated as follows, where the genericity condition concerns only a
finite jet of $V$. The jet order is independent of $v$, and the competing
potential $W$ is arbitrary in $\mathcal V_v$.

\begin{theorem}\label{thm:all-frequency-inverse}
There exists an even integer $L^*$ such that for every 
positive nonresonant frequency pair $v$, there is an
$\mathcal R$-invariant dense $G_\delta$ set
$\mathfrak G_{L^*,v}\subset J_{L^*,v}$ of full Lebesgue measure
with the following property: for every $V\in\mathcal V_v$ with
$j^{L^*}V\in\mathfrak G_{L^*,v}$,
\[
 \bigl\{W\in\mathcal V_v:
      B^{[2r]}(W)=B^{[2r]}(V)\ \text{for }0\leq r\leq4\bigr\}
   =\{V\circ g:g\in\mathcal R\}.
\]
\end{theorem}

In \cite{S}, genericity is relative to the class of
$\mathbb Z_2$-symmetric potentials. Theorem~\ref{thm:all-frequency-inverse}
establishes recovery of \emph{generic nonsymmetric potentials}, the generic condition exclude any relection symmetry invariance of the potentials. The interesting point is that the absence of symmetry
increases the number of independent constraints obtained from the QBNF,
even though it also increases the number of unknown Taylor coefficients. This phenomenon of non symmetric genericity had also appeared in the recovery of potential in dimension one in \cite{CdV11}.

\bigskip

For real analytic potentials on the plane, equality of the Taylor
series at the origin implies equality everywhere. Let $\mathcal A_v$
consist of the real analytic functions on $\mathbb R^2$ whose Taylor
series at the origin belong to $\mathcal V_v$. We use the relative
topology induced by the holomorphic-germ topology on
$C^\omega(\mathbb R^2;\mathbb R)$, as in \cite[Appendix~A]{S}.
More precisely, a sequence $V^{(m)}\to V$ in $\mathcal A_v$ whenever the
potentials $V^{(m)}$ and $V$ admit holomorphic extensions
$\widetilde V^{(m)}$ and $\widetilde V$ to a common open neighborhood
$U$ of $\mathbb R^2$ in $\mathbb C^2$ and
\[
 \sup_{z\in K}\bigl|\widetilde V^{(m)}(z)-\widetilde V(z)\bigr|
 \longrightarrow 0
 \qquad\text{for every compact } K\subset U.
\]

\begin{theorem}\label{thm:intro-analytic}
There is an $\mathcal R$-invariant dense $G_\delta$ set
$\mathcal G_v\subset\mathcal A_v$ such that, for every
$V\in\mathcal G_v$ and $W\in\mathcal A_v$,
\[
 B^{[2r]}(W)=B^{[2r]}(V)\quad(0\leq r\leq4)
 \quad\Longrightarrow\quad
 W=V\circ g\ \text{on }\mathbb R^2\quad\text{for some }g\in\mathcal R.
\]
\end{theorem}
\bigskip

 We next pass from the QBNF data to spectral data and formulate the global spectral consequence
in the analytic class.

Let $\mathcal A_v^{\mathrm{trap}}$ consist of those $V\in\mathcal A_v$
for which the origin is the unique global minimum and
$V^{-1}([0,\varepsilon])$ is compact for some $\varepsilon>0$.
We give this space the relative topology of $\mathcal A_v$.
For $V\in\mathcal A_v^{\mathrm{trap}}$ the spectrum of $P_\hbar^V$
below $\varepsilon$ is discrete. Denote its eigenvalues in increasing
order, counted with multiplicity, by $\lambda_N^V(\hbar)$.
 Following
\cite{CdV09}, we write
\[
 \operatorname{Spec}_{\mathrm{sc}}(P_\hbar^V)
   =\bigl([\lambda_N^V(\hbar)]_{O(\hbar^\infty)}\bigr)_{N\geq1}.
\]
Thus equality of semiclassical spectra means that
$\lambda_N^V(\hbar)-\lambda_N^W(\hbar)=O(\hbar^M)$ as $\hbar\downarrow0$
for every fixed $N\geq1$ and every $M\geq1$.

The QBNF determines the expansion of each eigenvalue of fixed
index \cite{CVN08}. Conversely, under the nonresonance assumption,
the collection of these expansions determines the operator normal
form and hence its Weyl symbol \cite{CdV09}.
Thus for $V,W\in\mathcal A_v^{\mathrm{trap}}$ we have
\[
 \operatorname{Spec}_{\mathrm{sc}}(P_\hbar^V)
 =\operatorname{Spec}_{\mathrm{sc}}(P_\hbar^W)
 \quad\Longleftrightarrow\quad \B(V)=\B(W).
\]
One may also prescribe the exact spectrum in a fixed interval
$[0,\delta]$, where $0<\delta<\varepsilon$. Denote this spectrum,
including multiplicities, by $\operatorname{Spec}_{\delta}(P_\hbar^V)$.

\begin{theorem}\label{cor:spectral-determination}
There is an $\mathcal R$-invariant dense $G_\delta$ set
$\mathcal G_v^{\mathrm{trap}}\subset\mathcal A_v^{\mathrm{trap}}$
such that, for every $V\in\mathcal G_v^{\mathrm{trap}}$ and
$W\in\mathcal A_v^{\mathrm{trap}}$,
\[
 \operatorname{Spec}_{\mathrm{sc}}(P_\hbar^V)
 =\operatorname{Spec}_{\mathrm{sc}}(P_\hbar^W)
 \quad\Longrightarrow\quad
 W=V\circ g\ \text{on }\mathbb R^2\quad\text{for some }g\in\mathcal R.
\]
The same conclusion holds if, for some fixed sufficiently small
$\delta>0$, the spectra $\operatorname{Spec}_\delta(P_\hbar^V)$ and
$\operatorname{Spec}_\delta(P_\hbar^W)$ agree for all sufficiently
small $\hbar>0$.
\end{theorem}

\subsection*{Idea of the proof and organization} The key idea to remove the symmetry condition on the potential is not only consider the equality of the QBNF of two compared potentials, but introduce the the first variations of their QBNF. In \cite{S}, a certain well-chosen index of the first variation was used to furnish additional equality, we develop the full first variation framework in the current paper.


Section~\ref{sec:normalization} introduces the quantumn Birkhoff normal form $B(V)$ and computes its first variation $DB_V(U)=d/dt|_{t=0}B(V+tU).$
A key property is that, if the variation $U$ starts in degree $d\geq3$,
all terms nonlinear in $U$ have Weyl degree at least $2d-2$. Below
this degree the first variation equals the full difference
$\B(V+U)-\B(V)$.

Section~\ref{sec:first-block} compares the first two layers at a single
Weyl degree $2N$. Suppose $N\geq3$, $V_3\ne0$ and the Taylor terms
through degree $2N-2$ are known. These two layers impose only $2N$
independent linear conditions on the $4N+1$ coefficients of
$(V_{2N-1},V_{2N})$. Thus $2N+1$ parameters remain free.

Section~\ref{app:tail} shows how the first five layers determine the Taylor
series once the $21$-jet $j^{21}V$ is known. We analyze  the first variation $DB_V(U)$ by extracting the contribution of the lowest degree in the variation $U=W-V$ of the two comparing potentials $V,W$ and the lowest degree in the normalization generator coming from $V_3$. Assuming vanishing of the first variation of QBNF up to order $2N+6$, then the variation $U$ must vanishes for the sucessive degree $2N$ and $2N+1$ with generic condition on the seven jet $j^7V$. We reduce the problem to the injectivity problem of a finite dimensional linear system which depends polynomially on the the finite jet of $V$. The genericity result is thus obtained by a single worked concrete example.

Section~\ref{sec:initial} recovers $j^{21}V$ once $V_3$ is known.
Suppose $V$ and $W$ have the same generic cubic but different $21$-jets.
If their first five layers agree through a sufficiently large even Weyl
degree $L$, we estimate the rank of the linearization of the difference of the QBNF in $(V,W)$.
A dimension count combined with Sard's theorem then excludes such a $W$ for a generic $j^LV$.

Section~\ref{sec:cubic} recovers $V_3$ up to coordinate reflections.
Suppose $V$ and $W$ are such that $W_3$ and the four cubics
$V_3\circ g$, $g\in\mathcal R$, are pairwise distinct.
If their first five layers agree through a sufficiently large even Weyl
degree $L$, we obtain a system of equations whose linearization in
$(V,W)$ has full row rank. The same dimension argument by Sard's theorem then excludes
such a $W$ for a generic $j^LV$. The genericity condition is independent
of $v$.

The appendices collect the results on momentum degrees and introduction to Fischer adjoints.

\section{Normal form and homological equations}\label{sec:normalization}


We work in the algebra $\cW$ of formal power series in $(x,p,\hbar)$
with the Weyl grading
\[
 \deg x_i=\deg p_i=1,\qquad \deg\hbar=2.
\]
Write a formal symbol $A\in\cW$ as $A=\sum_{m\geq0}A_m$, where
$A_m$ is a homogeneous polynomial of Weyl degree $m$. For $A\ne0$,
the \emph{order} of $A$ is the least $m$ for which $A_m\ne0$.
If $A$ is even in $\hbar$, we write $[A]_m^{[2a]}$ for the
coefficient of $\hbar^{2a}$ in $A_m$ and call $a$ the
\emph{quantum index}. Every monomial of $[A]_m^{[2a]}$ has
ordinary degree $m-4a$ in $(x,p)$.

We  use the usual
multiindex notation, with $|\alpha|=\alpha_1+\alpha_2$ and
$\alpha!=\alpha_1!\alpha_2!$ for $\alpha\in\mathbb N^2$.
Our convention for the Poisson bracket is
\[
 \{A,C\}=\sum_{i=1}^2
       \bigl(\partial_{p_i}A\,\partial_{x_i}C
             -\partial_{x_i}A\,\partial_{p_i}C\bigr).
\]
For $q\geq0$, define
\[
 \{A,C\}_q
   :=\sum_{|\alpha|+|\beta|=q}
      (-1)^{|\beta|}\frac{q!}{\alpha!\beta!}
      (\partial_p^\alpha\partial_x^\beta A)
      (\partial_x^\alpha\partial_p^\beta C).
\]
Thus $\{A,C\}_0=AC$ and $\{A,C\}_1=\{A,C\}$.
The Moyal product and its commutator are defined by
\[
 A*C:=\sum_{q\geq0}\frac1{q!}
                 \left(\frac{\hbar}{2i}\right)^q\{A,C\}_q,
 \qquad [A,C]_*:=A*C-C*A.
\]
We allow complex coefficients in the Moyal product.
Since $\{C,A\}_q=(-1)^q\{A,C\}_q$, its commutator gives the
Moyal derivation
\[
 D_AC:=\frac{i}{\hbar}[A,C]_*
     =\sum_{a\geq0}
        \frac{(-1)^a\hbar^{2a}}{2^{2a}(2a+1)!}
                      \{A,C\}_{2a+1}.
\]
Thus $D_AC$ is real and even in $\hbar$ whenever $A$ and $C$ are.
Since $H_V$ is real and independent of $\hbar$, the generators
and the normal form constructed below are real and even in $\hbar$.

If $A$ and $C$ are homogeneous of Weyl degrees $r$ and $s$, then
$D_AC$ is homogeneous of degree $r+s-2$.
Indeed, the bracket of order $2a+1$ differentiates each factor
$2a+1$ times and its factor $\hbar^{2a}$ has Weyl degree $4a$.
Every term therefore has degree
$r+s-2(2a+1)+4a=r+s-2$.
In particular, $D_A$ raises the input degree by $r-2$.

Since $H_2$ is quadratic, all its Moyal corrections vanish. Set
\[
 \Lh A:=D_AH_2=\{A,H_2\}
       =\sum_{i=1}^2v_i
           (x_i\partial_{p_i}A-p_i\partial_{x_i}A).
\]
The Hamiltonian flow for $H_2$ is the harmonic flow
\begin{equation}\label{eq:harmonic-flow}
 \Phi_t=R_{(v_1t,v_2t)},\qquad
 R_\theta=R_{\theta_1}\oplus R_{\theta_2},\qquad
 R_{\theta_i}=
 \begin{pmatrix}
  \cos\theta_i&\sin\theta_i\\
  -\sin\theta_i&\cos\theta_i
 \end{pmatrix}.
\end{equation}
\begin{definition}
For a polynomial $F(x,p)$, we define its average over
harmonic tori by
\begin{equation}\label{eq:torus-average}
 \Pi F=\frac1{(2\pi)^2}\int_0^{2\pi}\int_0^{2\pi}
                         F\circ R_\theta\,d\theta_1\,d\theta_2.
\end{equation}
The  averaging operator $\Pi$ extends to formal symbols coefficientwise in
$\hbar$ and in the homogeneous degree.
\end{definition}

\begin{lemma}\label{lem:harmonic-average}
The averaging operator $\Pi$ on $\mathbb R[x,p]$ is a
projection onto $\mathbb R[\Omega_1,\Omega_2]$.
\end{lemma}
\begin{proof}
Put $z_i=x_i+i p_i$. Since
$z_i\circ R_\theta=e^{-i\theta_i}z_i$, $\bar z_i\circ R_{\theta}=e^{i\theta_i}\bar z_i$, one has
\[
 (z^\alpha\bar z^\beta)\circ R_\theta
   =e^{-i\langle\theta,\alpha-\beta\rangle}z^\alpha\bar z^\beta,
 \qquad \text{where}\,\,
 \langle\theta,\alpha-\beta\rangle
       =\sum_{i=1}^2\theta_i(\alpha_i-\beta_i).
\]
Integrating in each angle gives
\[
 \Pi(z^\alpha\bar z^\beta)=
 \begin{cases}
  \Omega_1^{\alpha_1}\Omega_2^{\alpha_2},&\alpha=\beta,\\
  0,&\alpha\ne\beta.
 \end{cases}
\]
Thus $\Pi$ fixes the action monomials and kills all other complex
monomials. It preserves real coefficients, proving the assertion.
\end{proof}

A formal symbol $A$ is \emph{resonant} if $\Pi A=A$.
For the even powers of $\hbar$ used here, the resonant symbols
are precisely the series in $\Omega_1,\Omega_2,\hbar^2$.

\begin{lemma}\label{lem:homological-equation}
For every $F\in \mathbb R[x,p]$, there is a unique  $A\in \mathbb R[x,p]$ satisfying
\[
 \Lh A=-(1-\Pi)F,\qquad \Pi A=0.
\]
If $F$ is homogeneous of ordinary degree $d$, every monomial of
$A$ has degree $d$.
\end{lemma}
\begin{proof}
On the complex monomials,
\begin{equation}\label{eq:homological-inverse}
 \Lh(z^\alpha\bar z^\beta)
   =i\langle v,\alpha-\beta\rangle z^\alpha\bar z^\beta,\qquad
 \Lh^{-1}(z^\alpha\bar z^\beta)
   =\frac{z^\alpha\bar z^\beta}{i\langle v,\alpha-\beta\rangle}
   \quad(\alpha\ne\beta).
\end{equation}
Nonresonance of $v$ makes the denominator nonzero exactly when
$\alpha\ne\beta$. Hence $\ker\Lh=\operatorname{range}\Pi$,
and $\Lh$ is invertible on $\ker\Pi$.
The required solution is $A=-\Lh^{-1}(1-\Pi)F$.
The diagonal formula preserves degree. Complex conjugation preserves
the equation and the zero-average condition, so uniqueness makes
$A$ real when $F$ is real.
\end{proof}

For a formal generator $S=\sum_{m\geq3}S_m$ and a formal symbol $A$, define
\[
 e^{D_S}A=\sum_{n\geq0}\frac{D_S^nA}{n!}.
\]
Each $D_{S_m}$ raises Weyl degree by $m-2\geq1$, so every
homogeneous component of this exponential is a finite sum.
Associativity of the Moyal product \cite[Lemma~B.2]{S} gives
\[
 D_S(A*C)=(D_SA)*C+A*(D_SC).
\]
Applying this identity repeatedly and summing the exponential
series gives
\begin{equation}\label{eq:moyal-automorphism}
 e^{D_S}(A*C)=(e^{D_S}A)*(e^{D_S}C),\qquad
 (e^{D_S})^{-1}=e^{-D_S}.
\end{equation}
Thus $e^{D_S}$ is a formal Moyal automorphism.

\begin{theorem}\label{prop:normalization-recursion}
For every real formal potential $V$ with the fixed nonresonant
quadratic part, there is a unique pair of real formal series
\[
 S(V)=\sum_{m\geq3}S_m(V),\qquad
 \B(V)=H_2+\sum_{N\geq2}B_{2N}(V)
\]
in even powers of $\hbar$, with $S_m$ and $B_{2N}$ homogeneous
of Weyl degrees $m$ and $2N$, such that
\[
 \Pi S_m(V)=0,\qquad \Pi B_{2N}(V)=B_{2N}(V),\qquad
 e^{D_{S(V)}}H_V=\B(V).
\]
\end{theorem}
\begin{proof}
Suppose $S_3,\ldots,S_{m-1}$ have been chosen and put
\begin{equation}\label{eq:normalization-input}
 F_m=\bigl[e^{D_{S_3+\cdots+S_{m-1}}}H_V\bigr]_m.
\end{equation}
In Weyl degree $m$, adding $S_m$ contributes only
$D_{S_m}H_2=\Lh S_m$. Every other term containing $S_m$ either
acts on a term of degree at least three or contains an additional
bracket, and therefore has degree greater than $m$.
The degree-$m$ normalization equation for $e^{D_{S(V)}}H_V=\B(V)$is consequently $ F_m+\Lh S_m=B_m$.  Hence
\begin{equation}\label{eq:normalization-components}
 B_m=\Pi F_m,\qquad S_m=-\Lh^{-1}(1-\Pi)F_m.
\end{equation}
Start with $F_3=V_3$, we can recursively construct $S_m$ and $B_m$ to obtain the asserted pair $(S(V),\B(V))$ and prove its uniqueness.
 All operations preserve real
coefficients and even powers of $\hbar$. Every resonant monomial
$\hbar^{2a}\Omega_1^b\Omega_2^c$ has even Weyl degree, so $B_m=0$
for odd $m$.
\end{proof}

In the following, for every formal symbol $A$, we write
\[
 T_VA=e^{D_{S(V)}}A,\qquad T_VH_V=\B(V).
\]

\begin{lemma}\label{lem:parameter-dependence}
For $m\geq3$, both $S_m(V)$ and $B_m(V)$ depend polynomially on
$j^mV$. More precisely, in a term of the recursive expansion of $S_m(V)$ or $B_m(V)$,
let $d_1,\ldots,d_k\geq3$ be the degrees of some or all of the
Taylor monomials of $V$ used to get that term, counted with
multiplicity. Then
\begin{equation}\label{eq:parameter-degree-bound}
 m\geq 2+\sum_{\nu=1}^k(d_\nu-2).
\end{equation}
Equality holds when every occurrence of a Taylor monomial of $V$
of degree at least three in the term is counted.
\end{lemma}
\begin{proof} Recall that $S_m$ and $B_m$ are obtained by the normalization equations \eqref{eq:normalization-input} and \eqref{eq:normalization-components}.
Since $D_{S_r}$ raises Weyl degree by $r-2\geq1$, only finitely
many brackets contribute to $F_m$ in \eqref{eq:normalization-input}.
Expanding each earlier generator $S_r(V)$ by
\eqref{eq:normalization-components} expresses $F_m$ in terms of
$H_2$ and the Taylor monomials of $V_3,\ldots,V_m$.
The Moyal brackets are bilinear, and $\Pi$ and $\Lh^{-1}$ are fixed
linear maps preserving Weyl degree.

For a homogeneous input $C_p$ of Weyl degree $p$ and a generator
$S_q$ of Weyl degree $q$, the bracket $D_{S_q}C_p$ contributes only
in Weyl degree $m=p+q-2$. For a nonzero bracket,
\[
 m-2=\deg(D_{S_q}C_p)-2
     =\bigl(\deg(S_q)-2\bigr)+\bigl(\deg(C_p)-2\bigr).
\]
Thus the Weyl degree minus two adds under the recursion procedure.
In the expansion of $S_m$ or $B_m$, an input Taylor monomial $x^\alpha$
of degree $d=|\alpha|$ contributes $\deg(x^\alpha)-2=d-2$ to $m-2$,
and the quadratic Hamiltonian $H_2$ contributes $\deg(H_2)-2=0$. Starting
with $F_3=V_3$, induction through the recursion therefore
proves both polynomial dependence on the input Taylor terms
and the identity
\(
 m-2=\sum_{\nu=1}^k(d_\nu-2)
\)
when $d_1,\ldots,d_k$ are all the input degrees used in a term.

Since each $d_\nu\geq3$, the identity implies $d_\nu\leq m$
for every input monomial. Hence $S_m$ and $B_m$ depend
polynomially on $j^mV$. Restricting the sum to the selected
occurrences gives \eqref{eq:parameter-degree-bound}.
\end{proof}


For $g=(g_1,g_2)\in \mathcal R=\{\pm 1\}^2$ and a formal symbol $A$, define the reflection
\[
 R_g(x_1,x_2,p_1,p_2)
       =(g_1x_1,g_2x_2,g_1p_1,g_2p_2),\qquad
 R_g^*A=A\circ R_g.
\]
The map $R_g$ preserves both harmonic actions: $\Omega_i\circ R_g=\Omega_i$ for $i=1,2$.

\begin{proposition}\label{prop:reflection-invariance}
For every real formal potential $V$ with the fixed quadratic part and every $g\in \mathcal R$,
\[
 \B(V\circ g)=\B(V).
\]
\end{proposition}
\begin{proof}
Each symplectic area form is preserved, since
$d(g_ix_i)\wedge d(g_ip_i)=g_i^2\,dx_i\wedge dp_i=dx_i\wedge dp_i$.
Each pair of derivatives in the formula for $\{A,C\}_q$ introduces
the same sign $g_i$ twice. Since $g_i^2=1$, the chain rule gives
\[
 \{R_g^*A,R_g^*C\}_q=R_g^*\{A,C\}_q.
\]
It follows term by term that
\[
 R_g^*(A*C)=(R_g^*A)*(R_g^*C),\qquad
 R_g^*\exp(D_S)=\exp(D_{R_g^*S})R_g^*.
\]
The map $R_g$ commutes with the phase rotations, so $R_g^*$ commutes with $\Pi$. Applying $R_g^*$ to the normalization identity gives
\[
 \exp(D_{R_g^*S})H_{V\circ g}=R_g^*\B(V)=\B(V).
\]
The last equality holds because the normal form is a series in the actions and $\hbar^2$. Also $\Pi(R_g^*S)=R_g^*\Pi S=0$. We have therefore obtained a normalization of $H_{V\circ g}$ with the same resonant output. Uniqueness of the normal form gives the claim.
\end{proof}

\begin{lemma}\label{lem:resonant-averaging}
The resonant formal series commute under the Moyal product. For formal symbols $A,C$ with $\Pi C=C$, one has
\[
 \Pi(A*C)=(\Pi A)*C,\qquad
 \Pi(C*A)=C*(\Pi A),\qquad \Pi D_AC=0.
\]
\end{lemma}
\begin{proof}
Let $A$ be arbitrary and let $\Pi C=C$. Since the rotation $R_\theta$
is symplectic and $C\circ R_\theta=C$,
\[
 (A*C)\circ R_\theta=(A\circ R_\theta)*C,\qquad
 (C*A)\circ R_\theta=C*(A\circ R_\theta).
\]
Averaging in $\theta$ gives the first  two product identities and $\Pi D_AC=D_{\Pi A}C$.

By Lemma~\ref{lem:harmonic-average}, $\Pi A$, $C$ and $\Pi D_AC$
depend on $(x,p)$ only through the actions, so all three are even
under $p\mapsto-p$. Each summand of $\{\Pi A,C\}_{2a+1}$ takes
$2a+1$ momentum derivatives of the two even symbols in total.
Thus $D_{\Pi A}C$ is odd under $p\mapsto-p$. Its equality with the
even symbol $\Pi D_AC$ gives $\Pi D_AC=D_{\Pi A}C=0$.
Since $\Pi A$ ranges over all resonant symbols, $(\Pi A)*C=C*(\Pi A)$
also proves that any two resonant symbols commute.
\end{proof}

\bigskip

 For a potential $V$ with
the fixed quadratic part and a potential variation $U$ of order at least three, define the variation of the normal form $\B$ at $V$ in the direction $U$ by
\[
 D\B_V(U):=\left.\frac{d}{dt}\B(V+tU)\right|_{t=0}.
\]
Here $\B(V+tU)$ is obtained by normalizing the perturbed potential
$V+tU$ with its own normalizing transformation $T_{V+tU}$. All differentials of $\B$ are understood degree by degree as
differentials of finite polynomial maps.

\begin{lemma}\label{lem:comparison}
Let $U$ be a potential
variation of order  $d\geq3$. Then
\[
 D\B_V(U)=\Pi T_VU,\qquad
 \bigl[\B(V+U)-\B(V)\bigr]_m=[D\B_V(U)]_m
 \quad(m<2d-2).
\]
\end{lemma}
\begin{proof}
Put $S_\varepsilon=S(V+\varepsilon U)$ and $S=S(V)$. Write
$DS_V(U)=\left.\partial_\varepsilon S_\varepsilon\right|_{\varepsilon=0}$
and $\partial_UT_V=\left.\partial_\varepsilon T_{V+\varepsilon U}
\right|_{\varepsilon=0}$. In each Weyl degree, integration of
$\partial_t(e^{tD_{S_\varepsilon}}e^{(1-t)D_S})$ gives
\[
 e^{D_{S_\varepsilon}}-e^{D_S}
 =\int_0^1 e^{tD_{S_\varepsilon}}
            (D_{S_\varepsilon}-D_S)e^{(1-t)D_S}\,dt .
\]
Differentiate at $\varepsilon=0$ and compose on the right with
$T_V^{-1}=e^{-D_S}$, we obtain
\begin{equation}\label{eq:normalizer-derivative}
 (\partial_UT_V)T_V^{-1}
 =\int_0^1 e^{tD_S}D_{DS_V(U)}e^{-tD_S}\,dt
 =\int_0^1 D_{e^{tD_S}DS_V(U)}\,dt .
\end{equation}
By \eqref{eq:moyal-automorphism}, $e^{tD_S}$
preserves the Moyal product. Thus for any formal symbols $A,C$,
\[
 e^{tD_S}D_Ce^{-tD_S}A
 =\frac{i}{\hbar}\bigl((e^{tD_S}C)*A-A*(e^{tD_S}C)\bigr)
 =D_{e^{tD_S}C}A .
\]

Differentiating $T_VH_V=\B(V)$ in the direction $U$ and applying
\eqref{eq:normalizer-derivative}  gives
\begin{equation}\label{eq:variation-identity}
 D\B_V(U)=T_VU+\int_0^1 D_{e^{tD_S}DS_V(U)}\B(V)\,dt .
\end{equation}
Since $\B(V)$ is resonant, Lemma~\ref{lem:resonant-averaging} gives
$\Pi D_{e^{tD_S}DS_V(U)}\B(V)=0$ for every $t$. Each
$\B(V+\varepsilon U)$ is resonant as well, so $\Pi D\B_V(U)=D\B_V(U)$.
Applying $\Pi$ to \eqref{eq:variation-identity} proves the first identity.

At Weyl degree $m$, the map $\varepsilon\mapsto[\B(V+\varepsilon U)]_m$
is polynomial. Every term of degree at least two in $\varepsilon$
contains at least two Taylor factors from $U$, each of degree at
least $d$. By \eqref{eq:parameter-degree-bound}, such a term has
Weyl degree at least $2+2(d-2)=2d-2$. For $m<2d-2$ the polynomial
is therefore affine, and its difference between $\varepsilon=1$ and
$\varepsilon=0$ equals its derivative $[D\B_V(U)]_m$ at zero.
\end{proof}

We consider the coefficient spaces for the homological
equations. Denote
\[
 \Pp_d=\mathbb R[x_1,x_2]_d.
\]
For $\epsilon_1,\epsilon_2\in\{0,1\}$ and $d\geq0$, define the subspaces with given parity of the coordinates:
\[
 \Pp_d^{\epsilon_1\epsilon_2}
 =\operatorname{span}\{x_1^rx_2^s:r+s=d,\ 
                  r\equiv\epsilon_1,\ s\equiv\epsilon_2\pmod2\}.
\]
For $N\geq1$, this gives the direct sums
\[
 \Pp_{2N-1}=\Pp_{2N-1}^{10}\oplus \Pp_{2N-1}^{01},\qquad
 \Pp_{2N}=\Pp_{2N}^{00}\oplus \Pp_{2N}^{11}.
\]
We also write $\Pp=\mathbb R[x_1,x_2]$.
Take the bases $e_{N,i}^{\epsilon_1\epsilon_2}$ of the above subspaces by
\begin{equation}\label{eq:wei-bases}
\begin{aligned}
 e_{N,i}^{10}&=x_1^{2N-1-2i}x_2^{2i},
       &0\leq i\leq N-1,&\qquad e_{N,i}^{10}\in \Pp_{2N-1}^{10},\\
 e_{N,i}^{01}&=x_1^{2N-2-2i}x_2^{2i+1},
       &0\leq i\leq N-1,&\qquad e_{N,i}^{01}\in \Pp_{2N-1}^{01},\\
 e_{N,i}^{00}&=x_1^{2N-2i}x_2^{2i},
       &0\leq i\leq N,&\qquad e_{N,i}^{00}\in \Pp_{2N}^{00},\\
 e_{N,i}^{11}&=x_1^{2N-1-2i}x_2^{2i+1},
       &0\leq i\leq N-1,&\qquad e_{N,i}^{11}\in \Pp_{2N}^{11}.
\end{aligned}
\end{equation}
Each displayed family is  ordered by increasing $i$.
The resonant basis is
\begin{equation}\label{eq:wei-resonant-basis}
 r_{N,i}^{[q]}=\Omega_1^{N-q-i}\Omega_2^i,\qquad
 0\leq q\leq N,\qquad 0\leq i\leq N-q.
\end{equation}
For integers $N\geq0$ and $0\leq q\leq N$, define
\[
 \mathsf N_{2N}^{[q]}
   =\operatorname{span}_{\mathbb R}
      \{r_{N,i}^{[q]}:0\leq i\leq N-q\}.
\]
Thus $B_{2N}^{[2a]}(V)\in\mathsf N_{2N}^{[2a]}$
for $0\leq2a\leq N$.

\section{The affine freedom in the first two quantum layers}\label{sec:first-block}

Suppose that $V_2,\ldots,V_{2N-2}$ are known, where $N\geq3$.
In this section we determine all pairs $(V_{2N-1},V_{2N})$
compatible with the two prescribed coefficients $B_{2N}^{[0]}(V)$
and $B_{2N}^{[2]}(V)$. In \cite{S}, it is shown that in $\mathbb Z_2$ symmetric case, where $(V_{2N-1},V_{2N})$ belongs to the space $\Pp_{2N-1}^{10}\oplus \Pp_{2N}^{00}$, the compatible pairs form an affine space of dimension one. In the general case, where addition space $\Pp_{2N-1}^{01}\oplus \Pp_{2N}^{11}$ is also available, we will show that exactly $2N$ more degrees of freedom appear. Thus, in total, the compatible pairs form an affine space of dimension $2N+1$.

The first generator needed for reconstruction solves the cubic
homological equation. Write
\[
 V_3=a_{30}x_1^3+a_{21}x_1^2x_2+a_{12}x_1x_2^2+a_{03}x_2^3,
 \qquad
 \delta_1=v_1^2-4v_2^2,\quad \delta_2=v_2^2-4v_1^2.
\]
Both denominators are nonzero by nonresonance.

\begin{lemma}\label{lem:explicit-cubic-generator}
The degree-three term in $S=S(V)$ is $S_3=S_{30}+S_{12}+S_{21}+S_{03}$, where
\begin{equation}\label{eq:explicit-cubic-generator}
\begin{split}
 S_{30}&=-\frac{a_{30}}{v_1}
             \left(x_1^2p_1+\frac23p_1^3\right),\\
 S_{12}&=\frac{a_{12}}{v_1\delta_1}
 \left((-v_1^2+2v_2^2)p_1x_2^2
            +2v_2^2p_1p_2^2+2v_1v_2x_1x_2p_2\right),\\
 S_{21}&=\frac{a_{21}}{v_2\delta_2}
 \left((-v_2^2+2v_1^2)p_2x_1^2
            +2v_1^2p_2p_1^2+2v_1v_2x_1x_2p_1\right),\\
 S_{03}&=-\frac{a_{03}}{v_2}
             \left(x_2^2p_2+\frac23p_2^3\right).
\end{split}
\end{equation}
\end{lemma}
\begin{proof}
Since $\Pi V_3=0$, Lemma~\ref{lem:homological-equation} gives
$S_3=-\Lh^{-1}V_3$. Write $z_i=x_i+i p_i$, so that
$x_i=(z_i+\bar z_i)/2$. Expanding the cubic monomials and applying
\eqref{eq:homological-inverse}, with conjugate terms paired, gives
\[
 \begin{aligned}
 \Lh^{-1}(x_1^3)
   &=\frac14\operatorname{Im}\left(
       \frac{z_1^3}{3v_1}+\frac{3z_1^2\bar z_1}{v_1}\right),\\
 \Lh^{-1}(x_1x_2^2)
   &=\frac14\operatorname{Im}\left(
       \frac{z_1z_2^2}{v_1+2v_2}
       +\frac{2z_1z_2\bar z_2}{v_1}
       +\frac{z_1\bar z_2^2}{v_1-2v_2}\right).
 \end{aligned}
\]
Substituting $z_i=x_i+i p_i$ and multiplying by $-a_{30}$ and
$-a_{12}$, respectively, yields $S_{30}$ and $S_{12}$ in
\eqref{eq:explicit-cubic-generator}. Exchanging $x_1$ with $x_2$ and $v_1$ with $v_2$
gives $S_{03}$ and $S_{21}$.
\end{proof}


For the restriction of the cubic quantum bracket to position
polynomials, set
\begin{equation}\label{eq:cubic-response-coefficients}
\begin{aligned}
 \mu_{30}&=\frac{a_{30}}{6v_1},&
 \mu_{12}&=-\frac{a_{12}v_2^2}{2v_1\delta_1},\\
 \mu_{21}&=-\frac{a_{21}v_1^2}{2v_2\delta_2},&
 \mu_{03}&=\frac{a_{03}}{6v_2}.
\end{aligned}
\end{equation}
\begin{lemma}\label{lem:cubic-quantum-action}
For every position polynomial $F=F(x)$, the coefficient of $\hbar^2$ in $D_{S_3}F$ is
\begin{equation}\label{eq:cubic-response-on-polynomials}
 -\frac1{24}\{S_3,F\}_3
 =\mu_{30}\partial_1^3F+\mu_{21}\partial_1^2\partial_2F
       +\mu_{12}\partial_1\partial_2^2F+\mu_{03}\partial_2^3F.
\end{equation}
\end{lemma}
\begin{proof}
Since $F=F(x)$, all three momentum derivatives in the $\hbar^2$
coefficient of $D_{S_3}F$ act on the cubic $S_3$. Thus
\[
 -\frac1{24}\{S_3,F\}_3
 =-\frac14\sum_{|\alpha|=3}\frac{\partial_p^\alpha S_3}{\alpha!}
                             \partial_x^\alpha F
 =-\frac14 S_3(0,\partial_x)F.
\]
Formula~\eqref{eq:explicit-cubic-generator} gives the coefficients of
$-\tfrac14 S_3(0,p)$ in \eqref{eq:cubic-response-coefficients}.
\end{proof}

\bigskip

Set
\[
 c_r=4^{-r}\binom{2r}{r}\quad(r\geq0),\qquad
 \varepsilon_{N,i}=c_{N-i}c_i.
\]

\begin{lemma}\label{lem:basis-average}
For the bases in \eqref{eq:wei-bases}, we have
\begin{equation}\label{eq:basis-average}
 \Pi e_{N,i}^{00}=\varepsilon_{N,i}r_{N,i}^{[0]},\qquad
 \Pi e_{N,i}^{10}=\Pi e_{N,i}^{01}=\Pi e_{N,i}^{11}=0.
\end{equation}
The restriction
$\Pi:\Pp_{2N}^{00}\to\mathsf N_{2N}^{[0]}$
is an isomorphism.
\end{lemma}
\begin{proof}
Write $z_k=x_k+i p_k$, so $x_k=(z_k+\bar z_k)/2$ for $k=1,2$.
By Lemma~\ref{lem:harmonic-average}, $\Pi$ retains only terms with
equal powers of $z_k$ and $\bar z_k$ for each $k$. The binomial
expansion therefore gives,
\[
 \begin{aligned}
 \Pi e_{N,i}^{00}
   &=2^{-2N}\binom{2N-2i}{N-i}\binom{2i}{i}
       z_1^{N-i}\bar z_1^{N-i}z_2^i\bar z_2^i\\
   &=c_{N-i}c_i\,\Omega_1^{N-i}\Omega_2^i
     =\varepsilon_{N,i}r_{N,i}^{[0]}.
 \end{aligned}
\]
Each of $e_{N,i}^{10}$, $e_{N,i}^{01}$ and $e_{N,i}^{11}$ has an
odd exponent in at least one coordinate, so its expansion has no
term with equal powers of $z_k$ and $\bar z_k$ in that coordinate.
Their averages are therefore zero. In the bases
$(e_{N,i}^{00})_{i=0}^N$ and $(r_{N,i}^{[0]})_{i=0}^N$, the matrix
of $\Pi$ is $\operatorname{diag}(\varepsilon_{N,0},\ldots,
\varepsilon_{N,N})$. All diagonal entries are positive, proving
that the restriction is an isomorphism.
\end{proof}


Put $V^{<N}=\sum_{d=2}^{2N-2}V_d$. After subtracting the normal-form
coefficients determined by this lower jet, the prescribed data are
\[
 \begin{aligned}
 Y_N&=B_{2N}^{[2]}(V)-B_{2N}^{[2]}(V^{<N})
                   \in\mathsf N_{2N}^{[2]},\\
 Z_N&=B_{2N}^{[0]}(V)-B_{2N}^{[0]}(V^{<N})
                   \in\mathsf N_{2N}^{[0]}.
 \end{aligned}
\]
Fix the cubic generator $S_3=-\Lh^{-1}V_3$. Define
\begin{equation}\label{eq:first-block-components}
\begin{aligned}
 Q_N&:\Pp_{2N-1}\longrightarrow\mathsf N_{2N}^{[2]},
 & Q_N(F)&=-\frac1{24}\Pi\{S_3,F\}_3,\\
 C_N&:\Pp_{2N-1}\longrightarrow\mathsf N_{2N}^{[0]},
 & C_N(F)&=\Pi\{S_3,F\},\\
 E_N&:\Pp_{2N}\longrightarrow\mathsf N_{2N}^{[0]},
 & E_N(F)&=\Pi F.
\end{aligned}
\end{equation}
The maps $Q_N$ and $C_N$ depend only on $V_3$ and the fixed
frequencies; $E_N$ is harmonic averaging. Set
\begin{equation}\label{eq:first-block-operator}
 A_N=
 \begin{pmatrix}Q_N&0\\ C_N&E_N\end{pmatrix}:
 \Pp_{2N-1}\oplus\Pp_{2N}
 \longrightarrow\mathsf N_{2N}^{[2]}\oplus\mathsf N_{2N}^{[0]}.
\end{equation}

\begin{proposition}\label{prop:first-block}
For $F\in\Pp_{2N-1}$ and $G\in\Pp_{2N}$, the potential
$V^{<N}+F+G$ has the prescribed coefficients $B_{2N}^{[0]}(V)$
and $B_{2N}^{[2]}(V)$ if and only if
\begin{equation}\label{eq:first-block-equation}
 A_N\begin{pmatrix}F\\ G\end{pmatrix}
       =\begin{pmatrix}Y_N\\ Z_N\end{pmatrix}.
\end{equation}
\end{proposition}
\begin{proof}
By Lemma~\ref{lem:comparison}, we have
\[
 \bigl(\B(V^{<N}+F+G)-\B(V^{<N})\bigr)_{2N}
       =\bigl[\Pi T_{V^{<N}}(F+G)\bigr]_{2N}.
\]
Each factor $D_{S_m}$ raises Weyl degree by $m-2$. Thus at degree $2N$ in the expansion $T_{V^{<N}}(F+G)$, the only contributed terms are $G$ and $D_{S_3}F$. Since $S_3$ is cubic, its Moyal derivation has only
the first and third brackets. Consequently,
\[
 \bigl[\Pi T_{V^{<N}}(F+G)\bigr]_{2N }
   =\Pi(G+D_{S_3}F)
   =E_NG+C_NF+\hbar^2Q_NF.
\]
We conclude since $B_{2N}$ depends only on $j^{2N}V$, by Lemma~\ref{lem:parameter-dependence}.
\end{proof}

\begin{proposition}\label{prop:first-affine-family}
If $V_3\ne0$ and $N\geq3$, then $A_N$ is surjective and
\begin{equation}\label{eq:first-block-kernel}
 \ker A_N
 =\Bigl\{\bigl(F,-(E_N^{00})^{-1}C_NF+H\bigr):
          F\in\ker Q_N,\ H\in\Pp_{2N}^{11}\Bigr\},
\end{equation}
where $E_N^{00}=E_N|_{\Pp_{2N}^{00}}$. In particular, for every $(Y_N,Z_N)\in\mathsf N_{2N}^{[2]}\oplus\mathsf N_{2N}^{[0]}$,
the fiber $A_N^{-1}(Y_N,Z_N)$ is a nonempty affine space of dimension
$2N+1$.
\end{proposition}
\begin{proof}
We first prove that $Q_N$ is surjective. Let $\Pi^{-1}$ denote the
inverse of $\Pi:\Pp_{2N-4}^{00}\to\mathsf N_{2N}^{[2]}$, and put
\[
 m(x)=\mu_{30}x_1^3+\mu_{21}x_1^2x_2
             +\mu_{12}x_1x_2^2+\mu_{03}x_2^3.
\]
Equip homogeneous polynomial spaces with the Fischer product
\begin{equation}\label{eq:fischer-inner-product}
 \langle x^\alpha,x^\beta\rangle=\alpha!\,\delta_{\alpha\beta}.
\end{equation}
For $F\in\Pp_{2N-1}$, \eqref{eq:cubic-response-on-polynomials} and
\eqref{eq:first-block-components} give $Q_NF=\Pi(m(\partial_x)F)$.
By Lemma~\ref{lem:basis-average},
\[
 m(\partial_x)F-\Pi^{-1}Q_NF\in\Pp_{2N-4}^{11}.
\]
Since $\Pp_{2N-4}^{11}\perp\Pp_{2N-4}^{00}$ in the Fischer product,
for every $g\in\Pp_{2N-4}^{00}$ we obtain
\[
 \langle\Pi^{-1}Q_NF,g\rangle
   =\langle m(\partial_x)F,g\rangle
   =\langle F,m(x)g\rangle,
\]
where the last equality follows from $(\partial_i)^*=x_i$.
Thus the adjoint of $\Pi^{-1}Q_N$ is multiplication by $m(x)$.
Since $V_3\ne0$, formula \eqref{eq:cubic-response-coefficients}
gives $m(x)\ne0$. Multiplication by $m(x)$ is injective, so
finite-dimensional duality implies that $\Pi^{-1}Q_N$, and hence
$Q_N$, is surjective. Consequently,
\[
 \dim\ker Q_N=\dim\Pp_{2N-1}-\dim\mathsf N_{2N}^{[2]}
             =2N-(N-1)=N+1.
\]

By Lemma~\ref{lem:basis-average}, $E_N^{00}$ is an isomorphism and
$E_N$ vanishes on $\Pp_{2N}^{11}$. Since
$\Pp_{2N}=\Pp_{2N}^{00}\oplus\Pp_{2N}^{11}$,
\eqref{eq:first-block-equation} is equivalent to
\[
 Q_NF=Y_N,\qquad
 G=(E_N^{00})^{-1}(Z_N-C_NF)+H,\qquad H\in\Pp_{2N}^{11}.
\]
Surjectivity of $Q_N$ now gives surjectivity of $A_N$. Taking
$Y_N=Z_N=0$ gives \eqref{eq:first-block-kernel}. Each fiber is
a translate of $\ker A_N$ and hence has dimension
$\dim\ker Q_N+\dim\Pp_{2N}^{11}=(N+1)+N=2N+1$.
\end{proof}


\section{Recovery above a prescribed 21-jet}\label{app:tail}

In Section~\ref{sec:first-block} we compared the first two layers
at a fixed Weyl degree $2N$. We now compare the first five layers
at different Weyl degrees and recover the potential up to a finite jet.

For $m\geq3$, the map $j^mV\mapsto(V_3,\ldots,V_m)$ identifies
$J_{m,v}$ with the coefficient space $\Jj_m$, where
\begin{equation}\label{eq:jet-space-dimension}
 \Jj_m=\bigoplus_{d=3}^m\Pp_d,\qquad
 D_m=\dim\Jj_m=\tfrac12(m+1)(m+2)-6 .
\end{equation}

\begin{theorem}\label{thm:high-tail}
For each positive nonresonant frequency pair $v$, there is a residual
set $\mathcal G_{7,v}\subset\Jj_7$ of full Lebesgue measure such that,
for all $V,W\in\mathcal V_v$ with $j^7V\in\mathcal G_{7,v}$ and
$j^{21}W=j^{21}V$,
\[
 \bigl(B^{[2r]}(W)\bigr)_{r=0}^4
 =\bigl(B^{[2r]}(V)\bigr)_{r=0}^4\implies W=V.
\]
\end{theorem}

For $m\geq3$, let $\mathcal N_m(V)$ be the vector of coefficients
of the first five QBNF layers through Weyl degree $m$.
For a potential variation $U=\sum_{d\geq3}U_d$, $U_d\in\Pp_d$,
the differential of $\mathcal N_m$ at $V$ in the direction $U$ is
\[
 D\mathcal N_m(V)[U]
   :=\left.\frac{d}{dt}\mathcal N_m(V+tU)\right|_{t=0}.
\]
Thus $D\mathcal N_m(V)[U]$ consists of the corresponding coefficients
 of $D\B_V(U)=\Pi T_VU$. More precisely, $D\mathcal N_m(V)[U]=0$ if and only if
 \[
  [D\B_V(U)]_{2q}^{[2b]}=0,
  \qquad
  0\leq b\leq4,\quad  2q\leq m.
 \]

\begin{proposition}\label{prop:five-layer-even}
Fix a positive nonresonant frequency pair $v$ and an integer $N\geq11$.
There is an open dense set $\mathcal O_{2N,v}\subset\Jj_7$ of full
Lebesgue measure such that, for every $V\in\mathcal V_v$ with
$j^7V\in\mathcal O_{2N,v}$, we have
$X,Y\ne0$ and, for every variation $U$,
\[
 j^{2N-1}U=0,\qquad D\mathcal N_{2N+6}(V)[U]=0
 \quad\Longrightarrow\quad U_{2N}=U_{2N+1}=0.
\]
\end{proposition}

\begin{proof}[Proof of Theorem~\ref{thm:high-tail}]
For the given $v$, let $\mathcal O_{2N,v}$ be as in
Proposition~\ref{prop:five-layer-even} and put
$\mathcal G_{7,v}=\bigcap_{N\geq11}\mathcal O_{2N,v}$.
Since each $\mathcal O_{2N,v}$ is open and dense in $\Jj_7$ and has
full Lebesgue measure, $\mathcal G_{7,v}$ is residual and has full
Lebesgue measure.

Suppose $j^7V\in\mathcal G_{7,v}$ and put $U=W-V$. The common $21$-jet
gives $j^{21}U=0$. Let $N\geq11$ and assume $j^{2N-1}U=0$.
Since $2N+6<2(2N)-2$, Lemma~\ref{lem:comparison} and equality
of the first five layers give
\[
 D\mathcal N_{2N+6}(V)[U]
   =\mathcal N_{2N+6}(W)-\mathcal N_{2N+6}(V)=0 .
\]
Proposition~\ref{prop:five-layer-even} yields $U_{2N}=U_{2N+1}=0$,
hence $j^{2N+1}U=0$. Induction from $N=11$ gives $W=V$.
\end{proof}

By the key observation of the polynomial dependence of the QBNF on the Taylor coefficients of the potential, the follow proposition gives a genericity statement of injectivity from a single example.

\begin{proposition}\label{prop:generic-polynomial-rank}
Let $\Xi_1,\Xi_2$ be finite-dimensional real vector spaces.
Suppose that, in fixed bases, the entries of the matrix of the
linear map $\mathcal I^V:\Xi_1\to\Xi_2$ are polynomials in
$V\in\mathbb R^n$. If $\operatorname{rank}\mathcal I^{V^*}\geq r$
for some $V^*\in\mathbb R^n$ and some integer $r\geq0$, then
\[
 \{V\in\mathbb R^n:\operatorname{rank}\mathcal I^V\geq r\}
\]
is open and dense in $\mathbb R^n$ and has full Lebesgue measure.
In particular, if $\mathcal I^{V^*}$ is injective, then
$\mathcal I^V$ is injective for generic $V$.
\end{proposition}
\begin{proof}
For $r=0$ or $n=0$ the set is all of $\mathbb R^n$. Assume $r,n\geq1$.
We have $\operatorname{rank}\mathcal I^V\geq r$ if and only if
at least one $r\times r$ minor of the matrix of $\mathcal I^V$
is nonzero. Since the minors are continuous, the set is open.

Choose an $r\times r$ minor $P$ with $P(V^*)\ne0$. For any
$V\in\mathbb R^n$, the polynomial
\[
 p(t)=P\bigl((1-t)V+tV^*\bigr)
\]
has only finitely many zeros, since $p(1)=P(V^*)\ne0$. Hence
 
As $(1-t)V+tV^*\to V$ when $t\downarrow0$, the set is dense.

The same argument shows that every line through $V^*$ meets
$\{V:\operatorname{rank}\mathcal I^V<r\}$ in only finitely many
points. Thus this exceptional set has Lebesgue measure zero, by
integration in polar coordinates centered at $V^*$ for $n\geq2$
and directly for $n=1$. Taking $r=\dim\Xi_1$ proves the last assertion.
\end{proof}

\bigskip

Let $S_3=-\mathcal L^{-1}V_3$ be the cubic generator, given by
Lemma~\ref{lem:explicit-cubic-generator}. The cubic change acts on
a formal symbol $A$ by
\[
 \exp(D_{S_3})A=\sum_{a\geq0}\frac1{a!}D_{S_3}^aA.
\]

For a phase-space polynomial $F$, set
\[
 \widehat M F:=-\frac1{24}\{S_3,F\}_3.
\]
Thus $D_{S_3}F=\{S_3,F\}+\hbar^2\widehat M F$.
By Lemma~\ref{lem:cubic-quantum-action}, the restriction of
$\widehat M$ to position polynomials is $M=X+Y$, where
\begin{equation}\label{eq:cubic-differential-shorthand}
\begin{split}
 X&=\mu_{30}\partial_1^3+\mu_{12}\partial_1\partial_2^2,\\
 Y&=\mu_{21}\partial_1^2\partial_2+\mu_{03}\partial_2^3,
 \qquad M=X+Y.
\end{split}
\end{equation}

\begin{lemma}\label{lem:cubic-conjugation}
For $F\in\Pp_d$ and integers $d,a\geq0$,
\begin{equation}\label{eq:cubic-highest-quantum-coefficient}
 \left[\frac1{a!}D_{S_3}^aF\right]_{d+a}^{[2a]}
     =\frac1{a!}M^aF.
\end{equation}
Every monomial of $M^aF$ has degree $d-3a$.
\end{lemma}
\begin{proof}
Each factor $D_{S_3}=\{S_3,\cdot\}+\hbar^2\widehat M$ raises the Weyl degree by one and is affine
in $\hbar^2$. Thus the coefficient of $\hbar^{2a}$ in $D_{S_3}^aF$
comes only from taking $\hbar^2\widehat M$ in every factor, so
$[D_{S_3}^aF]_{d+a}^{[2a]}=\widehat M^aF=M^aF$. Since $M^a$ consists
of derivatives of order $3a$, the degree assertion follows.
\end{proof}


The coefficients of the QBNF are polynomials in the harmonic actions,
whereas the Taylor terms of the potential are polynomials in the
position variables. To compare them directly, we identify each
resonant polynomial with the unique position polynomial even in each
coordinate having the same harmonic average. Under this identification,
harmonic averaging of a position polynomial reduces to taking its
even part in each coordinate.

\begin{definition}\label{def:position-projections} For a position polynomial $f\in\mathbb R[x_1,x_2]$, let $E_0$ be the projection onto the position polynomials even in each coordinate, given by
\[
 E_0f=\frac14\sum_{g\in\mathcal R}f\circ g.  
\]
Given a phase-space polynomial $F\in\mathbb R[x,p]$, define
\[
 \rho F=\sum_{r,s\geq0}
       \frac{[\Omega_1^r\Omega_2^s]\Pi F}{c_rc_s}
       x_1^{2r}x_2^{2s}\in\mathbb R[x_1^2,x_2^2],
\]
where $[\Omega_1^r\Omega_2^s]\Pi F$ denotes the coefficient of
$\Omega_1^r\Omega_2^s$ in the oscillator average $\Pi F$ and
$c_r=4^{-r}\binom{2r}{r}$ for $r\geq0$.
\end{definition}

\begin{lemma}\label{lem:averaging-position-coordinates}
For every $F\in\mathbb R[x,p]$, the equation
\[
 \Pi h=\Pi F,\qquad h\in\mathbb R[x_1^2,x_2^2],
\]
has the unique solution $h=\rho F$. Moreover, $\rho(\Pi F)=\rho F$.
For every $f\in\mathbb R[x_1,x_2]$,
\[
 \Pi f=\Pi(E_0f),\qquad \rho f=E_0f.
\]
In particular, $\Pi f=0$ if and only if $E_0 f=0$.
\end{lemma}
\begin{proof}
By Lemma~\ref{lem:basis-average}, $\Pi$ is injective on
$\mathbb R[x_1^2,x_2^2]$ and
\(
 \Pi(x_1^{2r}x_2^{2s})=c_rc_s\Omega_1^r\Omega_2^s.
\)
Applying $\Pi$ to the defining sum for $\rho F$ therefore gives
$\Pi(\rho F)=\Pi F$, which proves existence and uniqueness. Since
\(
 \Pi\bigl(\rho(\Pi F)\bigr)=\Pi^2F=\Pi F,
\)
we get $\rho(\Pi F)=\rho F$ by uniqueness..

Every monomial of $f-E_0f$ has an odd exponent in at least one
coordinate. Lemma~\ref{lem:basis-average} thus gives $\Pi f=\Pi(E_0f)$.
As $E_0f\in\mathbb R[x_1^2,x_2^2]$, uniqueness gives $\rho f=E_0f$,
and injectivity on this space gives the last equivalence.
\end{proof}

\begin{definition}\label{def:input-bound-loss}
For $m\geq3$ and $a\geq0$, the \emph{input bound} of a homogeneous term $F_m^{[2a]}$of Weyl degree $m$
and quantum index $a$ is $m-a$. 

Let $D_{S_m}^{[2a]}$ denote the
coefficient of $\hbar^{2a}$ in $D_{S_m}$. The \emph{loss} of the
factor $\hbar^{2a}D_{S_m}^{[2a]}$ is $\ell=m-2-a$.
When the indices $m$ and $a$ are specified, we also call $\ell$
the loss of  $D_{S_m}^{[2a]}$.
The loss of an ordered composition of such factors is the sum
of their losses.
\end{definition}

Lemma~\ref{lem:input-bound} will show that an input $U_d$ can contribute to
$[D\B_V(U)]_m^{[2a]}$ only for $d\leq m-a$. This explain why we call $m-a$ the input bound.  

The normalization factor $\hbar^{2a}D_{S_m}^{[2a]}$ raises Weyl degree
by $m-2$ and quantum index by $a$. For an input term of Weyl degree
$k$ and quantum index $b$, the corresponding output indices are
$k+m-2$ and $b+a$. Thus its loss is precisely the increase
in input bound:
\[
 \ell=\bigl[(k+m-2)-(b+a)\bigr]-(k-b)=m-2-a .
\]

For a product of normalization factors
$\hbar^{2a_i}D_{S_{m_i}}^{[2a_i]}$, $1\leq i\leq n$, the losses
add as increases in input bound. Indeed, on a homogeneous potential
input $F\in\Pp_d$, the output has Weyl degree
$d+\sum_{i=1}^n(m_i-2)$ and quantum index $\sum_{i=1}^n a_i$.
Its input bound is therefore
\[
 d+\sum_{i=1}^n(m_i-2)-\sum_{i=1}^n a_i
   =d+\ell,\qquad
 \ell=\sum_{i=1}^n(m_i-2-a_i).
\]
If this output contributes to a component of input bound $q$,
then $q=d+\ell$. Thus the total loss is $\ell=q-d$, the amount
by which the input degree lies below the input bound.

\begin{definition}\label{def:operator-degrees}
Let $\mathcal D$ be a differential operator with polynomial coefficients,
written in the form
\[
 \mathcal D=\sum_{\gamma,\eta}c_{\gamma,\eta}(x,p)
                 \partial_x^\gamma\partial_p^\eta,
 \qquad c_{\gamma,\eta}\in\mathbb R[x,p].
\]
The \emph{coefficient degree} of $\mathcal D$ is
\[
 \deg_{\rm coeff}\mathcal D
   =\max_{c_{\gamma,\eta}\ne0}\deg_{x,p}c_{\gamma,\eta},
 \qquad \deg_{\rm coeff}0=-\infty.
\]
A nonzero operator $\mathcal D$ has \emph{net degree} $q\in\mathbb Z$,
written as $\deg_{\rm net}\mathcal D=q$, if for every homogeneous
polynomial $F(x,p)$ of degree $d$ with $\mathcal DF\ne0$,
the polynomial $\mathcal DF$ is homogeneous of degree $d+q$.
\end{definition}

For a nonzero homogeneous polynomial $c(x,p)$,
\[
 \deg_{\rm net}\bigl(c(x,p)\partial_x^\gamma\partial_p^\eta\bigr)
   =\deg_{x,p}c-|\gamma|-|\eta|.
\]
Since $D_{S_m}$ raises the Weyl degree by $m-2$ and $\hbar^{2a}$
has Weyl degree $4a$, we have
\[
 \deg_{\rm net}D_{S_m}^{[2a]}=(m-2)-4a=\ell-3a
 \qquad\text{if }D_{S_m}^{[2a]}\ne0.
\]
Net degrees add under composition.

\begin{lemma}\label{lem:loss-degree-bound}
Let $m\geq3$ and $a\geq0$ be integers. Suppose that $D_{S_m}^{[2a]}\ne0$,
and let $\ell=m-2-a$ be the loss of $\hbar^{2a}D_{S_m}^{[2a]}$. Then
\[
 \ell\geq0,\qquad
 0\leq\deg_{\rm coeff}D_{S_m}^{[2a]}\leq\ell-a+1=m-2a-1.
\]
In particular, $m\geq2a+1$.
Moreover, $\ell=0$ only if $(m,a)=(3,1)$, in which case
$D_{S_3}^{[2]}=\widehat M$.

For a product of $n$ nonzero normalization factors
$\hbar^{2a_i}D_{S_{m_i}}^{[2a_i]}$ with total loss
$\ell=\sum_{i=1}^n(m_i-2-a_i)$, we have
\[
 \deg_{\rm coeff}\!\left(D_{S_{m_n}}^{[2a_n]}\circ\cdots\circ
                         D_{S_{m_1}}^{[2a_1]}\right)
 \leq \ell+n-\sum_{i=1}^n a_i \leq 2\ell .
\]
\end{lemma}
\begin{proof}
Write $S_m=\sum_{b=0}^{\lfloor m/4\rfloor}\hbar^{2b}s_{m-4b}$,
where $s_{m-4b}(x,p)$ is homogeneous of degree $m-4b$.
For every phase-space polynomial $F(x,p)$, the Moyal formula gives that $D_{S_m}^{[2a]}F$ is a linear combination of terms of the form $\{s_{m-4b},F\}_{2(a-b)+1}$, with $0\leq b\leq a$ and $4b\leq m$. 
In the summand indexed by $b$, each polynomial coefficient of the
differential operator acting on $F$ is a scalar multiple of
$\partial_p^\alpha\partial_x^\beta s_{m-4b}$, with
$|\alpha|+|\beta|=2(a-b)+1$. Every nonzero such coefficient has degree
\[
 m-4b-\bigl(2(a-b)+1\bigr)
      =\ell-a+1-2b\leq\ell-a+1.
\]
Taking the sum over $b$ proves the coefficient-degree bound.

Since $D_{S_m}^{[2a]}\ne0$, at least one of these coefficients
is nonzero, so $\ell\geq a+2b-1$ for some $b\geq0$.
If $a\geq1$, this gives $\ell\geq0$; if $a=0$, then
$\ell=m-2\geq1$. Thus $\ell=0$ forces $a=1$, $b=0$, and $m=3$.
In this case $D_{S_3}^{[2]}=\widehat M$ by
Lemma~\ref{lem:cubic-conjugation}.

For the composition, put $\ell_i=m_i-2-a_i$.
The product rule shows that coefficient degrees are subadditive
under composition. Hence
\[
 \deg_{\rm coeff}\!\left(D_{S_{m_n}}^{[2a_n]}\circ\cdots\circ
                         D_{S_{m_1}}^{[2a_1]}\right)
 \leq\sum_{i=1}^n(\ell_i-a_i+1)
 =\ell+n-\sum_{i=1}^n a_i.
\]
If $\ell_i=0$, then  $a_i=1$; if $\ell_i>0$,
then $1-a_i\leq1\leq\ell_i$. Hence $1-a_i\leq\ell_i$ for every
$i$, and the last bound is at most $2\ell$.
Finally, the nonnegative integers $\ell_i$ sum to $\ell$, so at
most $\ell$ of them are positive.
\end{proof}

\begin{lemma}\label{lem:input-bound}
Let $a\geq0$, $m\geq4a$ and $d\geq3$ be integers with $d\geq m-a$.
For every $U_d\in\Pp_d$, we have
\[
 [D\B_V(U_d)]_m^{[2a]}=
 \begin{cases}
  0,&d>m-a,\\
  \Pi M^a U_d/a!,&d=m-a.
 \end{cases}
\]
\end{lemma}
\begin{proof}
By Lemma~\ref{lem:comparison}, $D\B_V(U_d)=\Pi T_VU_d$,
where $T_V=e^{D_{S(V)}}$. Since $\Pi$ preserves Weyl degree and
quantum index, it suffices to compute $[T_VU_d]_m^{[2a]}$.

Each normalization factor raises the Weyl degree, so we may assume
$m\geq d$. The input bound of $U_d$ is $d$. By
Definition~\ref{def:input-bound-loss}, every product of normalization
factors contributing to $[T_VU_d]_m^{[2a]}$ must have total loss
\(
 \ell=(m-a)-d.
\)
Each factor has nonnegative loss by Lemma~\ref{lem:loss-degree-bound}.
Hence $[T_VU_d]_m^{[2a]}=0$ if $d>m-a$.

Suppose $d=m-a$. Then the total loss is zero, so every factor has
loss zero. By Lemma~\ref{lem:loss-degree-bound}, the only possible
factor is $\hbar^2\widehat M$. Thus  $[D\B_V(U_d)]_m^{[2a]}=\Pi M^aU_d/a!$, where the factor $a!$ comes from the exponential expansion.
\end{proof}

\begin{corollary}\label{cor:normal-form-input-bound}
Let $a\geq0$ and $m\geq4a$ be integers. Then $B_m^{[2a]}(V)$
depends only on $j^{m-a}V$.
\end{corollary}
\begin{proof}
Suppose $j^{m-a}W=j^{m-a}V$ and put $U=W-V$.
Then $U_d=0$ for $d\leq m-a$. Applying
Lemma~\ref{lem:input-bound} to each remaining homogeneous term
of $U$ at the base potential $V+tU$ gives
\[
 [D\B_{V+tU}(U)]_m^{[2a]}=0\qquad(0\leq t\leq1).
\]
By Lemma~\ref{lem:parameter-dependence}, the coefficient
$B_m^{[2a]}$ is polynomial in a finite jet. Integration in $t$
 yields
\[
 B_m^{[2a]}(W)-B_m^{[2a]}(V)
 =\int_0^1[D\B_{V+tU}(U)]_m^{[2a]}\,dt=0.
\]
\end{proof}

\begin{corollary}\label{cor:loss-jet-dependence} The coefficients of
a product of nonzero normalization factors of total
loss $\ell$,  depend polynomially on
$j^{2\ell+3}V$. In particular, for $U\in \Pp_d$, the observation $y_{k,b}^V(U)$ depends polynomially on $j^{2(k-d)+3}V$. 
\end{corollary}
\begin{proof}
For a nonzero factor $\hbar^{2a}D_{S_m}^{[2a]}$ of loss $h=m-2-a$,
Lemma~\ref{lem:loss-degree-bound} gives $0\leq h-a+1$. Thus
$m=h+a+2\leq2h+3$. Each factor loss is nonnegative and sum
to $\ell$, so $h\leq\ell$ for each factor. By
Lemma~\ref{lem:parameter-dependence}, each generator $S_m$
depends polynomially on $j^mV$. 

For $U\in \Pp_d$, every product of normalization factors contributing to $[T_VU]_{k+b}^{[2b]}$ has total loss $\ell=k-d$, thus we conclude.
\end{proof}

\begin{definition}\label{def:observed-five}
Fix a base potential $V$ and a variation $U=\sum_{d\geq3}U_d$.
For integers $b,k$ with $0\leq b\leq4$,
$k\geq\max\{3,3b\}$, and $k+b$ even, define the {\it observation} at Weyl degree $k+b$ and quantum index $b$ by
\begin{equation}\label{eq:observed-five}
 y_{k,b}^V(U)=b!\,\rho\bigl([D\B_V(U)]_{k+b}^{[2b]}\bigr)
             =b!\,\rho\bigl([T_VU]_{k+b}^{[2b]}\bigr)
       \in \Pp_{k-3b}^{00}.
\end{equation}
\end{definition}

Notice that the second equality follows from $D\B_V(U)=\Pi T_VU$, since $\Pi$
preserves each Weyl degree and quantum index and $\rho\Pi=\rho$.

The observation $y_{k,b}^V(U)$ detects whether the QBNF coefficient
$B_{k+b}^{[2b]}(V+tU)$ changes to first order at $t=0$.
Indeed, $[D\B_V(U)]_{k+b}^{[2b]}$ is resonant, and $\rho$ is
injective on resonant polynomials by Lemma~\ref{lem:averaging-position-coordinates}. Hence
\[
 y_{k,b}^V(U)=0
 \quad\Longleftrightarrow\quad
 [D\B_V(U)]_{k+b}^{[2b]}=0 .
\]

For every pair $(k,b)$ in Definition~\ref{def:observed-five}, the input
bound of $y_{k,b}^V$ is $k$. By
Lemma~\ref{lem:input-bound}, we have
\begin{equation}\label{eq:observation-last-input}
 y_{k,b}^V(U)=y_{k,b}^V(j^{k-1}U)+E_0M^bU_k,
\end{equation}
where $M$ is formed by the cubic generator of $V$ as in \eqref{eq:cubic-differential-shorthand}.

\bigskip

For $g=(g_1,g_2)\in \mathcal R$, put $M^g=g_1X+g_2Y$. These four
constant-coefficient operators commute. With $\lambda$ an
indeterminate commuting with them, set
\begin{equation}\label{eq:cubic-characteristic}
 \mathcal P_M(\lambda)
 =\prod_{g\in \mathcal R}(\lambda-M^g)
 =\lambda^4-2\Sig\lambda^2+\Tau,
 \qquad \Sig=X^2+Y^2,\quad \Tau=(X^2-Y^2)^2.
\end{equation}
The operators $\Sig$ and $\Tau$ preserve both coordinate parities.
\begin{definition}\label{def:five-recurrence}
Fix a base potential $V$ and let $U=\sum_{d\geq3}U_d$
be a formal potential variation at $V$.
For even $k\geq12$, define the \emph{elimination operator} $\Gamma_k^V$ by
\begin{equation}\label{eq:five-recurrence}
 \Gamma_k^V(U)=y_{k,4}^V(U)-2\Sig\,y_{k,2}^V(U)+\Tau\,y_{k,0}^V(U)
       \in \Pp_{k-12}^{00}.
\end{equation}
\end{definition}

\begin{lemma}\label{prop:cubic-recurrence}
For every position polynomial $F$ and integer $a\geq0$, we have
\begin{equation}\label{eq:cubic-observation-recurrence}
 E_0M^{a+4}F=2\Sig E_0M^{a+2}F-\Tau E_0M^aF.
\end{equation}
Equivalently, $E_0e^{tM}F$ satisfies
$\mathcal P_M(\partial_t)E_0e^{tM}F=0$. In particular,
for every potential variation $U$ and even $k\geq12$,
\begin{equation}\label{eq:five-recurrence-cancels}
 \Gamma_k^V(U)=\Gamma_k^V(j^{k-1}U).
\end{equation}
\end{lemma}
\begin{proof}
In \eqref{eq:cubic-differential-shorthand}, the exponents of
$(\partial_{x_1},\partial_{x_2})$ have parities $(1,0)$ in $X$ and $(0,1)$ in $Y$.
For $g=(g_1,g_2)\in\mathcal R$, by the chain rule we have
\[
 (XF)\circ g=g_1X(F\circ g),\qquad (YF)\circ g=g_2Y(F\circ g).
\]
Thus $(MF)\circ g=M^g(F\circ g)$. Iterating this identity and averaging
over $\mathcal R$, we obtain
\[
 E_0e^{tM}F=\frac14\sum_{g\in \mathcal R}e^{tM^g}(F\circ g).
\]
Each exponential is a polynomial in $t$, since $M^g$ lowers
polynomial degree by three. For each $g$,
\[
 (\partial_t-M^g)e^{tM^g}(F\circ g)=0.
\]
Since $X,Y$ have constant coefficients and are independent of $t$,
the four operators $\partial_t-M^g$ commute. Thus for each $g\in \mathcal R$, we have
\[
 \begin{aligned}
 \mathcal P_M(\partial_t)\bigl(e^{tM^g}(F\circ g)\bigr)
 &=\left(\prod_{\gamma\in \mathcal R\setminus\{g\}}
            (\partial_t-M^\gamma)\right)
       (\partial_t-M^g)e^{tM^g}(F\circ g)\\
 &=0.
 \end{aligned}
\]
Applying this equality to the four summands in the formula for
$E_0e^{tM}F$ yields
\[
 \mathcal P_M(\partial_t)(E_0e^{tM}F)
 =\frac14\sum_{g\in \mathcal R}
     \mathcal P_M(\partial_t)\bigl(e^{tM^g}(F\circ g)\bigr)=0.
\]
Differentiating the above identity $a$ times with respect to $t$ and
evaluating at $t=0$, we obtain
\eqref{eq:cubic-observation-recurrence}, since
$\left.\partial_t^q(E_0e^{tM}F)\right|_{t=0}=E_0M^qF$
for every integer $q\geq0$.

Finally, substitute \eqref{eq:observation-last-input} into
\eqref{eq:five-recurrence}, the terms containing $U_k$ are
\[
 E_0M^4U_k-2\Sig E_0M^2U_k+\Tau E_0U_k=0.
\]
 This proves
\eqref{eq:five-recurrence-cancels}.
\end{proof}

For $F\in\Pp_d$ with $d\geq3$, we have $j^{d-1}F=0$. Thus, by
\eqref{eq:observation-last-input},
\[
 y_{d,b}^V(F)=E_0M^bF,\qquad
 0\leq b\leq4,\quad d\geq3b,\quad d+b\ \text{even}.
\]
These observations depend on $V$ only through its cubic term $V_3$.
For the two kernels below, the conditions $2N-1\geq9$ and $2N\geq12$
are together equivalent to $N\geq6$.

\begin{definition}\label{def:observation-kernels}
Given a base potential $V$ and an integer $N\geq6$, define the odd and
even kernels of observations by
\[
 \begin{aligned}
 K_N^{\rm o}(V_3)
   &=\{F\in\Pp_{2N-1}: y_{2N-1,b}^V(F)=0\ \text{for }b=1,3\},\\
 K_N^{\rm e}(V_3)
   &=\{F\in\Pp_{2N}: y_{2N,b}^V(F)=0\ \text{for }b=0,2,4\}.
 \end{aligned}
\]
We omit the argument $V_3$ when it is fixed.
\end{definition}

\begin{lemma}\label{lem:kernel-characterization}
Let $N\geq6$ and let $M=X+Y$ be determined by $V_3$ as in
\eqref{eq:cubic-differential-shorthand}. Then
\begin{equation}\label{eq:parityrelations}
 \begin{aligned}
 K_N^{\rm o}
   &=\{F\in\Pp_{2N-1}: E_0MF=E_0M^3F=0\}\\
   &=\{F\in\Pp_{2N-1}: MF\in\Pp_{2N-4}^{11},\ XYMF=0\},\\[3pt]
 K_N^{\rm e}
   &=\{F\in\Pp_{2N}: E_0F=E_0M^2F=0\}\\
   &=\{F\in\Pp_{2N}^{11}: XYF=0\}.
 \end{aligned}
\end{equation}
\end{lemma}
\begin{proof}
By \eqref{eq:observation-last-input}, the observations
$y_{k,b}^V(F)=E_0M^bF$ for $F\in \Pp_k$, the first equalities in \eqref{eq:parityrelations} follow immediately from the definitions of $K_N^{\rm o}$ and $K_N^{\rm e}$.
For $F\in\Pp_{2N-1}$, the two equations defining $K_N^{\rm o}$ are
$E_0MF=E_0M^3F=0$. For $F\in\Pp_{2N}$, by
\eqref{eq:cubic-observation-recurrence} with $a=0$, we have
\[
 E_0M^4F=2\Sig E_0M^2F-\Tau E_0F.
\]
Thus $F\in K_N^{\rm e}$ if and only if $E_0F=E_0M^2F=0$.

In both cases we have to solve $E_0P=E_0M^2P=0$, with $P=MF$ in
the odd case and $P=F$ in the even case. Since $P$ has even degree,
$E_0P=0$ if and only if $P$ is odd in each coordinate. For such
$P$, $\Sig P$ is odd in each coordinate and $XYP$ is even in each
coordinate. Hence
\[
 E_0M^2P=E_0(\Sig P+2XYP)=2XYP.
\]
This proves both identities in \eqref{eq:parityrelations}.
\end{proof}

\begin{lemma}\label{lem:separated-cubic-kernels}
Let $N\geq6$. The maps
\[
 \Pp_{2N-1}\longrightarrow \Pp_{2N-4}^{00}\oplus \Pp_{2N-10}^{00},
 \qquad F\longmapsto(E_0MF,E_0M^3F),
\]
and
\(
 XY:\Pp_{2N}^{11}\longrightarrow \Pp_{2N-6}^{00}
\)
are both surjective if and only if $X\ne0$ and $Y\ne0$.
Under this condition,
\[
 \dim K_N^{\rm o}=5,\qquad \dim K_N^{\rm e}=2.
\]
\end{lemma}
\begin{proof}
Assume $X\ne0$ and $Y\ne0$. Write $X(x),Y(x)$ for the polynomial
symbols obtained by replacing $\partial_i$ by $x_i$, and put
$m(x)=X(x)+Y(x)$. For the Fischer product
\eqref{eq:fischer-inner-product}, the identity
$\langle\partial_iF,h\rangle=\langle F,x_i h\rangle$ gives
\[
 X^*h=X(x)h,\qquad Y^*h=Y(x)h,\qquad M^*h=m(x)h.
\]
Thus each adjoint is multiplication by the corresponding symbol.
The distinct coordinate parities of $X(x)$ and $Y(x)$ imply
$m(x)\ne0$.

Since $E_0^*h=h$ for $h$ even in both coordinates, the adjoint of
$F\mapsto(E_0MF,E_0M^3F)$ is
\[
 (h_1,h_3)\longmapsto m(x)h_1+m(x)^3h_3,
 \qquad h_1\in \Pp_{2N-4}^{00},\quad h_3\in \Pp_{2N-10}^{00}.
\]
Suppose $m(x)h_1+m(x)^3h_3=0$, since $m(x)\neq 0$, one has
\[
 h_1+\bigl(X(x)^2+Y(x)^2\bigr)h_3+2X(x)Y(x)h_3=0.
\]
The first two terms are even in both coordinates, while the last
is odd in both coordinates. The parity decomposition therefore gives
$2X(x)Y(x)h_3=0$. Since $X(x)Y(x)$ is a nonzero polynomial,
$h_3=0$, and the preceding identity then gives $h_1=0$.
The adjoint is injective, so $F\mapsto(E_0MF,E_0M^3F)$ is surjective.

The adjoint of $XY:\Pp_{2N}^{11}\to \Pp_{2N-6}^{00}$ is
\[
 \Pp_{2N-6}^{00}\longrightarrow \Pp_{2N}^{11},\qquad
 h\longmapsto X(x)Y(x)h.
\]
Multiplication by the nonzero polynomial $X(x)Y(x)$ is injective,
so $XY$ is surjective as well. Conversely, if $X=0$ or $Y=0$,
then $XY=0$ and cannot map onto $\Pp_{2N-6}^{00}$, whose dimension
is $N-2>0$.

Under $X\ne0$ and $Y\ne0$, rank--nullity now gives
\[
 \dim K_N^{\rm o}=2N-\bigl((N-1)+(N-4)\bigr)=5,
 \qquad \dim K_N^{\rm e}=N-(N-2)=2.
\]
\end{proof}

\begin{lemma}\label{lem:even-observation-extension}
Let $N\geq5$ be an integer and suppose that $X,Y\ne0$ for the
base potential $V$. For $F\in\Pp_{2N}$ and $H\in\Pp_{2N+1}$,
we have $\Gamma_{2N+2}^V(F+H)=0$ if and only if there exists
$G\in\Pp_{2N+2}$ such that
\[
 y_{2N+2,b}^V(F+H+G)=0,\qquad b=0,2,4.
\]
\end{lemma}
\begin{proof}
Put $k=2N+2$ and write $G=G^{00}+G^{11}$ according to coordinate
parity. By \eqref{eq:observation-last-input} and $M^2=\Sig+2XY$,
the equations for $b=0,2$ are
\[
 G^{00}=-y_{k,0}^V(F+H),\qquad
 2XYG^{11}=-y_{k,2}^V(F+H)-\Sig G^{00}.
\]
The first equation determines $G^{00}$. By
Lemma~\ref{lem:separated-cubic-kernels} with $N+1\geq6$,
$XY:\Pp_k^{11}\to\Pp_{k-6}^{00}$ is surjective, so the second
equation admits a solution $G^{11}$.
For every such $G$, by \eqref{eq:five-recurrence}
and \eqref{eq:five-recurrence-cancels} we have
\[
 y_{k,4}^V(F+H+G)=\Gamma_k^V(F+H+G)=\Gamma_k^V(F+H).
\]
This proves the equivalence.
\end{proof}


\begin{lemma}\label{lem:separated-kernel-bases}
Let $V_3=6v_1x_1^3+6v_2x_2^3$ and $N\geq6$,
then
\begin{equation}\label{eq:endpointspace}
 K_N^{\rm e}(V_3)
 =\operatorname{span}_{\mathbb R}
      \{x_1^{2N-1}x_2,\ x_1x_2^{2N-1}\},
\end{equation}
\begin{equation}\label{eq:separated-kernel-modes}
 K_{N,\mathbb C}^{\rm o}(V_3)
 =\operatorname{span}_{\mathbb C}
   \{\ell_1^{2N-1},\ \ell_2^{2N-1},\ \ell_3^{2N-1},\ x_1^{2N-2}x_2,\ x_1x_2^{2N-2}\}.
\end{equation}
Here $K_{N,\mathbb C}^{\rm o}(V_3)$ denotes the odd kernel with complex coefficients, and $\ell_k(x)=x_1+\lambda_kx_2$ are the three linear forms with $\lambda_k^3=-1$, $k=1,2,3$.
\end{lemma}
\begin{proof}
Here $X=\partial_1^3$, $Y=\partial_2^3$. Both 
monomials $x_1^{2N-1}x_2$ and $x_1x_2^{2N-1}$ are annihilated by $XY$, and they are independent.
Since $\dim K_N^{\rm e}=2$, they form a basis.

For the odd kernel, $\partial_1\ell_k=1$ and
$\partial_2\ell_k=\lambda_k$, so repeated differentiation gives
\[
 M\ell_k^{2N-1}
 =(2N-1)(2N-2)(2N-3)(1+\lambda_k^3)\ell_k^{2N-4}=0,
\]
where the last equality uses $\lambda_k^3=-1$.
For $\{i,k\}=\{1,2\}$, the two remaining monomials satisfy
\[
 M(x_i^{2N-2}x_k)=\frac{(2N-2)!}{(2N-5)!}\,x_i^{2N-5}x_k .
\]
Both images belong to $\Pp_{2N-4}^{11}$ and are annihilated by $XY$.
By \eqref{eq:parityrelations}, all five polynomials belong to
$K_{N,\mathbb C}^{\rm o}$. 

To prove linear independence, write
\[
 \ell_k^{2N-1}=(x_1+\lambda_kx_2)^{2N-1}
 =\sum_{j=0}^{2N-1}\binom{2N-1}{j}\lambda_k^j x_1^{2N-1-j}x_2^j.
\]
Suppose that
\[
 \sum_{k=1}^3 a_k\ell_k^{2N-1}
 +b_1x_1^{2N-2}x_2+b_2x_1x_2^{2N-2}=0.
\]
Since $N\geq6$, we have $1<2j<2N-2$ for $j=1,2,3$. Thus the last
two monomials do not contribute to the coefficient of $x_1^{2N-1-2j}x_2^{2j}$.
Comparing these coefficients and dividing by $\binom{2N-1}{2j}$,
we obtain
\[
 \sum_{k=1}^3 a_k\lambda_k^{2j}
 =\sum_{k=1}^3 (a_k\lambda_k^2)(\lambda_k^2)^{j-1}=0,\qquad j=1,2,3.
\]
This is a Vandermonde system in $a_k\lambda_k^2$ at the distinct
nonzero points $\lambda_k^2=-1/\lambda_k$. Hence $a_1=a_2=a_3=0$.
Since the two remaining monomials are distinct, $b_1=b_2=0$.
By Lemma~\ref{lem:separated-cubic-kernels}, we have
$\dim_{\mathbb C}K_{N,\mathbb C}^{\rm o}=\dim_{\mathbb R}K_N^{\rm o}=5$.
Thus the five polynomials in \eqref{eq:separated-kernel-modes} form a basis.
\end{proof}

We use a mixed quintic term to distinguish the five odd kernel
directions, and a mixed sextic term to distinguish the two even
ones. Their homological generators are controlled by the same
invariant of free kinetic motion. Set
\begin{equation}\label{eq:kinetic-momentum}
 \mathsf J=v_2x_1p_2-v_1x_2p_1,\qquad
 J=v_2x_1\partial_2-v_1x_2\partial_1.
\end{equation}
The polynomial $\mathsf J$ is constant along
$x_i(t)=x_i(0)+tv_ip_i$, with $p$ fixed.
For a polynomial $A(x,p)$, denote by $A_{\langle r\rangle}$ the
sum of its monomials of total momentum degree $r$.

Lemma~\ref{lem:mixed-generators} in Appendix~\ref{app:kinetic-angular-proofs} gives the degree-five momentum terms of the two generators.

\begin{lemma}\label{lem:quintic-odd-variation}
There exists $P_5\in\operatorname{span}\{x_1^4x_2,x_1x_2^4\}$
such that, for every base potential $V$, every integer $N\geq6$
and every $F\in\Pp_{2N-1}$, the family $V(t)=V+tP_5$ satisfies
\begin{equation}\label{eq:odd-slope}
 \partial_t\Gamma_{2N}^{V(t)}(F)
   =4E_0M_5(3M^2-\Sig)F,
 \qquad \text{where}\,\,M_5=\partial_1^4\partial_2-\partial_1\partial_2^4.
\end{equation}
If $N\geq10$ and $V_3=6v_1x_1^3+6v_2x_2^3$, the map
$F\mapsto\partial_t\Gamma_{2N}^{V(t)}(F)$ is injective on $K_N^{\rm o}$.
Its complex linear extension maps $K_{N,\mathbb C}^{\rm o}$ onto
\begin{equation}\label{eq:five-quintic-images}
 \operatorname{span}_{\mathbb C}
 \{E_0\ell_1^n,E_0\ell_2^n,E_0\ell_3^n,x_1^n,x_2^n\},
\end{equation}
where $n=2N-12$ and the $\ell_i$ are the linear forms of
Lemma~\ref{lem:separated-kernel-bases}.
\end{lemma}
\begin{proof}
By Lemma~\ref{lem:mixed-generators}, for $\{i,k\}=\{1,2\}$ we have
$(\Lh^{-1}(x_i^4x_k))_{\langle5\rangle}=-\kappa_i p_i^4p_k$. We choose
\[
 P_5=16\left(\frac{x_1^4x_2}{\kappa_1}
                  -\frac{x_1x_2^4}{\kappa_2}\right).
\]
Then
\(
 (\Lh^{-1}P_5)_{\langle5\rangle}=-16(p_1^4p_2-p_1p_2^4).
\)
The degree-five homological equation therefore gives
$\partial_tS_5=-\Lh^{-1}P_5$. Set
$\widehat M_5=D_{-\Lh^{-1}P_5}^{[4]}$.
This is a constant-coefficient operator of order five on phase
space. On a position polynomial $F$, the fifth Moyal bracket
uses only momentum derivatives of the generator. In particular,
\[
 \frac1{2^4 5!}\{\kappa_i p_i^4p_k,F\}_5
       =\frac{\kappa_i}{16}\partial_i^4\partial_kF.
\]
Thus $\widehat M_5F=M_5F$ for every position polynomial $F$.

Now for $F\in \Pp_{N-1}$, by Corollary~\ref{cor:loss-jet-dependence}, the terms $y_{2N,b}^{V(t)}(F)$ depends only on $j^5V(t)$. The only possible
$t$-dependent factor is $D_{S_5}^{[4]}$. Its loss is one, so all
other factors in a product containing it have loss zero and equal $\widehat M$.
After differentiating in $t$, a term of quantum index $b\geq2$
therefore contains one $\widehat M_5$ and $b-2$ copies of
$\widehat M$. These constant-coefficient operators commute on
full phase space. The $b-1$ positions of $\widehat M_5$, together
with the exponential coefficient $1/(b-1)!$, give
\[
 \partial_t y_{2N,b}^{V(t)}(F)
   =\frac{b!}{(b-2)!}E_0M_5M^{b-2}F\quad(b=2,4),
 \qquad \partial_t y_{2N,0}^{V(t)}(F)=0.
\]
Since $M$ and $\Sig$ do not vary with $t$, substitution into
\eqref{eq:five-recurrence} proves \eqref{eq:odd-slope}.

For $V_3=6v_1x_1^3+6v_2x_2^3$, we have $M=\partial_1^3+\partial_2^3$
and $\Sig=\partial_1^6+\partial_2^6$. By
Lemma~\ref{lem:separated-cubic-kernels}, $\dim K_N^{\rm o}=5$.
Since $\dim\Pp_{2N-12}^{00}=N-5$, injectivity requires $N-5\geq5$.
Assume now that $N\geq10$.
With $\ell_i=x_1+\lambda_i x_2$ with $\lambda_i^3=-1$,
by \eqref{eq:separated-kernel-modes},
$\{\ell_1^{2N-1},\ell_2^{2N-1},\ell_3^{2N-1},x_1^{2N-2}x_2,x_1x_2^{2N-2}\}$ form a
basis of $K_{N,\mathbb C}^{\rm o}$.
Formula~\eqref{eq:odd-slope} sends these polynomials to
\[
 -16\lambda_i\frac{(2N-1)!}{n!}E_0\ell_i^n\quad(1\leq i\leq3),
 \qquad
 8\frac{(2N-2)!}{n!}x_1^n,
 \qquad -8\frac{(2N-2)!}{n!}x_2^n.
\]

Since $n=2N-12\geq8$ is even, by the definition of $E_0$ and the
binomial formula we have
\[
 E_0\ell_i^n
 =\tfrac12\bigl((x_1+\lambda_i x_2)^n+(x_1-\lambda_i x_2)^n\bigr)
 =\sum_{j=0}^{n/2}\binom{n}{2j}\lambda_i^{2j}x_1^{n-2j}x_2^{2j}.
\]
If
$\sum_{i=1}^3 a_i E_0\ell_i^n\in\operatorname{span}_{\mathbb C}\{x_1^n,x_2^n\}$,
then comparing the coefficients of the mixed monomials
$x_1^{n-2j}x_2^{2j}$ yields
\(
 \sum_{i=1}^3 a_i\lambda_i^{2j}=0,\, j=1,2,3.
\)
This is a Vandermonde system in
$a_i\lambda_i^2$ at the distinct nonzero points $\lambda_i^2=-1/\lambda_i$.
Hence $a_1=a_2=a_3=0$. Thus the five images form a basis of
the space in \eqref{eq:five-quintic-images}, proving injectivity.
\end{proof}


\begin{lemma}\label{lem:sextic-even-variation}
Let $V\in\mathcal V_v$ and  $N\geq11$. Set  $P_6=x_1^5x_2+x_1x_2^5$ and $V(t)=V+tP_6$ for $t\in\mathbb R$.
Then the linear map
\[
 \Pp_{2N}\longrightarrow\Pp_n^{00},\qquad
 F\longmapsto\partial_t\Gamma_{2N+2}^{V(t)}(F)
\]
is independent of $t$ and depends on $V$ only through $V_3$.

If $V_3=6v_1x_1^3+6v_2x_2^3$, then for every $F\in K_N^{\rm e}(V_3)$,
\[
 \partial_t\Gamma_{2N+2}^{V(t)}(F)\equiv 8E_0M_6\Sig F
 \pmod{\operatorname{span}\{x_1^{2N-10},x_2^{2N-10}\}},
\]
where $M_6=\tfrac1{16}J(\nu_1\partial_1^4+\nu_2\partial_2^4)$
and $\nu_1,\nu_2$ are as in Lemma~\ref{lem:mixed-generators}.
\end{lemma}
\begin{proof}
Put $k=2N+2$ and $n=k-12=2N-10$. Fix $F\in\Pp_{2N}$.
For $b=0,2,4$, each product in $T_{V(t)}$ contributing to
$y_{k,b}^{V(t)}(F)$ has total loss $2$.
If a factor $D_{S_m(V(t))}^{[2a]}$ depends on $t$, then $m\geq6$.
By Lemma~\ref{lem:loss-degree-bound}, its loss $h=m-2-a$ satisfies
$6\leq m\leq2h+3$ and $h\leq2$. Thus $h=2$ and
$(m,a)=(6,2)$ or $(7,3)$. All other factors have loss zero and
equal $\widehat M$.

By the degree-six homological equation,
we have $A:=\partial_t S_6(V(t))=-\Lh^{-1}P_6$.
By \eqref{eq:parameter-degree-bound}, each term of $S_7(V(t))$
containing $V_6+tP_6$ has exactly one further Taylor factor, from
$V_3$, since $(7-2)-(6-2)=3-2$. Thus $\partial_t S_7(V(t))$ is
bilinear in $P_6$ and $V_3$. The two possible differentiated factors
\[
 \widehat M_6=\partial_t D_{S_6(V(t))}^{[4]}=D_A^{[4]},\qquad
 \widehat L=\partial_t D_{S_7(V(t))}^{[6]}
\]
therefore depend only on $P_6$ and $V_3$. Since $\widehat M$, $\Sig$
and $\Tau$ depend only on $V_3$, by \eqref{eq:observed-five} and
\eqref{eq:five-recurrence} we obtain the first assertion.

Now suppose $V_3=6v_1x_1^3+6v_2x_2^3$ and $F\in K_N^{\rm e}(V_3)$.
By \eqref{eq:endpointspace}, $F$ is a linear combination of
$x_1^{2N-1}x_2$ and $x_1x_2^{2N-1}$. Among the derivatives of
order ten of $x_i^{2N-1}x_r$ with $\{i,r\}=\{1,2\}$, only
$\partial_i^9\partial_r$ survives $E_0$, and its value is a
multiple of $x_i^n$. Thus for every homogeneous constant-coefficient
differential operator $C$ of order ten in $(x,p)$,
\[
 \rho(CF)=E_0(CF)\equiv0. \quad \mod \operatorname{span}\{x_1^n,x_2^n\}
\]

By Lemma~\ref{lem:loss-degree-bound}, $\deg_{\rm coeff}\widehat L\leq2-3+1=0$.
Since $\widehat L$ lowers polynomial degree by seven, it involves
only seventh derivatives with constant coefficients.
For a position polynomial $f$, only momentum derivatives of $A$
occur in $\widehat M_6 f=\{A,f\}_5/(2^4 5!)$. By
Lemma~\ref{lem:mixed-generators} and the Moyal formula,
\[
 A_{\langle5\rangle}=\mathsf J(\nu_1p_1^4+\nu_2p_2^4),\qquad
 \left.\widehat M_6\right|_{\mathbb R[x_1,x_2]}
 =\tfrac1{16}J(\nu_1\partial_1^4+\nu_2\partial_2^4)=M_6.
\]

In the differentiated products the factors
$\hbar^2\widehat M$, $\hbar^4\widehat M_6$ and $\hbar^6\widehat L$
have quantum indices $1,2,3$, respectively. Thus the only product
at index two is $\hbar^4\widehat M_6$, and at index four the
indices are $3+1$ or $2+1+1$ in all possible orders.
By \eqref{eq:observed-five} and the expansion of $e^{D_{S(V(t))}}$,
\[
 \partial_t y_{k,0}^{V(t)}(F)=0,\qquad
 \partial_t y_{k,2}^{V(t)}(F)=2E_0M_6 F,
\]
\[
 \begin{aligned}
 \partial_t y_{k,4}^{V(t)}(F)
 &=\frac{4!}{2!}\rho\bigl((\widehat L\widehat M+\widehat M\widehat L)F\bigr)\\
 &\quad+\frac{4!}{3!}E_0\bigl((M_6M^2+MM_6M+M^2M_6)F\bigr).
 \end{aligned}
\]
Here $\widehat M$ and $\widehat M_6$ preserve position polynomials,
on which $\rho=E_0$. The products $\widehat L\widehat M$ and
$\widehat M\widehat L$ involve only tenth derivatives with constant
coefficients, so they vanish modulo $\operatorname{span}\{x_1^n,x_2^n\}$.

Since $M_6$ has linear coefficients, by the product rule each term
of $[M,M_6]$ or $[\Sig,M_6]$ differentiates a coefficient of $M_6$
exactly once. Thus $[M,M_6]M$, $M[M,M_6]$ and $[\Sig,M_6]$ also
involve only tenth derivatives with constant coefficients. Hence
\[
 E_0M^2M_6 F\equiv E_0MM_6M F\equiv E_0M_6M^2F,\qquad
 E_0\Sig M_6F\equiv E_0M_6\Sig F.
\]
Using $\Sig E_0=E_0\Sig$, we obtain
\[
 \partial_t y_{k,4}^{V(t)}(F)\equiv12E_0M_6M^2F,\qquad
 \Sig\partial_t y_{k,2}^{V(t)}(F)\equiv2E_0M_6\Sig F.
\]
Finally, by \eqref{eq:parityrelations}, $XYF=0$, so
$M^2F=(\Sig+2XY)F=\Sig F$. Substituting into \eqref{eq:five-recurrence},
we obtain
\[
 \partial_t\Gamma_k^{V(t)}(F)
 \equiv12E_0M_6\Sig F-4E_0M_6\Sig F=8E_0M_6\Sig F.
\]
\end{proof}

\begin{proof}[Proof of Proposition~\ref{prop:five-layer-even}]
Put $F=U_{2N}$ and $H=U_{2N+1}$. Suppose
\[j^{2N-1}U=0,\qquad D\mathcal N_{2N+6}(V)[U]=0.\] Then
$y_{2N,b}^V(U)=0$ for $b=0,2$, $y_{2N+1,b}^V(U)=0$ for $b=1,3$,
and $y_{2N+2,b}^V(U)=0$ for $b=0,2,4$, since the corresponding Weyl
degrees are at most $2N+6$. 
By \eqref{eq:observation-last-input} and  \eqref{eq:five-recurrence-cancels} and Lemma \ref{lem:even-observation-extension}, these equations write as
\begin{equation}\label{eq:even-five-equations}
 \begin{aligned}
 E_0F=E_0M^2F&=0,\\
 (E_0MH,E_0M^3H)&=-\bigl(y_{2N+1,1}^V(F),y_{2N+1,3}^V(F)\bigr),\\
 \Gamma_{2N+2}^V(F+H)&=0 .
 \end{aligned}
\end{equation}
This is a homogeneous linear system on $\Pp_{2N}\oplus\Pp_{2N+1}$.
Its entries are polynomial in $j^7V$ by
Corollary~\ref{cor:loss-jet-dependence},
since the largest loss is $(2N+2)-2N=2$. Let $\mathcal O_{2N,v}$
consist of the seven-jets for which \eqref{eq:even-five-equations}
has only the trivial solution. By
Proposition~\ref{prop:generic-polynomial-rank}, to prove that
$\mathcal O_{2N,v}$ is open, dense and of full measure, it suffices
to exhibit one such jet.

Take the family
\[
 V(t,u)=V_2+6v_1x_1^3+6v_2x_2^3+tP_5+uP_6,\qquad t,u\in\mathbb R,
\]
with $P_5,P_6$ from Lemmas~\ref{lem:quintic-odd-variation}
and~\ref{lem:sextic-even-variation}. By \eqref{eq:endpointspace},
the first equation in \eqref{eq:even-five-equations} gives
$F\in\operatorname{span}\{F_1,F_2\}$, where
$F_1=x_1^{2N-1}x_2$ and $F_2=x_1x_2^{2N-1}$.
Choose a real basis $H_1,\ldots,H_5$ of $K_{N+1}^{\rm o}$.
Put $n=2N-10$ and define
the vectors $A_i,B_k\in \Pp_n^{00}$ by
\[
 A_i=\partial_t\Gamma_{2N+2}^{V(t,0)}(H_i)\quad(1\leq i\leq5),
 \qquad B_k=\partial_u\Gamma_{2N+2}^{V(t,u)}(F_k)\quad(k=1,2).
\]
We claim that the seven vectors above are linearly independent. Indeed, suppose
\begin{equation}\label{eq:seven-vector-relation}
 \sum_{i=1}^5 a_iA_i+b_1B_1+b_2B_2=0.
\end{equation}

By Lemma~\ref{lem:quintic-odd-variation} in degree $2N+1$, the $A_i$
are constant and linearly independent. Their complex span is generated
by $E_0\ell_1^n,E_0\ell_2^n,E_0\ell_3^n,x_1^n,x_2^n$. Notice that $M\ell_q^n=0$ for $q=1,2,3$ and
$(X-Y)M=X^2-Y^2=\partial_1^6-\partial_2^6$ preserves each coordinate
parity, so
\[
 (X^2-Y^2)E_0\ell_q^n=E_0(X-Y)M\ell_q^n=0
 \qquad(1\leq q\leq3).
\]
Thus $(X^2-Y^2)A_i\in\operatorname{span}\{x_1^{n-6},x_2^{n-6}\}$
for every $i$.

By Lemma~\ref{lem:sextic-even-variation}, each $B_k$ is independent
of $t,u$ and equals $8E_0M_6\Sig F_k$ modulo
$\operatorname{span}\{x_1^n,x_2^n\}$. Here
$\Sig=\partial_1^6+\partial_2^6$ and
$M_6=J(\alpha\partial_1^4+\beta\partial_2^4)$ with $\alpha\beta\ne0$.
The operator $(\alpha\partial_1^4+\beta\partial_2^4)\Sig$ sends
$F_1,F_2$ to nonzero multiples of $x_1^{n-1}x_2,x_1x_2^{n-1}$,
respectively. Applying $J=v_2x_1\partial_2-v_1x_2\partial_1$
therefore gives, modulo the same pure powers,
\[
 B_1\equiv c_1x_1^{n-2}x_2^2,\qquad
 B_2\equiv c_2x_1^2x_2^{n-2},\qquad c_1c_2\ne0 .
\]
The mixed terms of $(X^2-Y^2)B_1$ and $(X^2-Y^2)B_2$ are thus
nonzero multiples of $x_1^{n-8}x_2^2$ and $x_1^2x_2^{n-8}$.
Since $n\geq12$, these two mixed monomials are distinct. After
applying $X^2-Y^2$ to \eqref{eq:seven-vector-relation}, gives $b_1=b_2=0$.
 The independence
of the $A_i$ gives $a_1=\cdots=a_5=0$, proving that
$A_1,\ldots,A_5,B_1,B_2$ are linearly independent.

Since $A_i$ is constant, we have
\[
 \Gamma_{2N+2}^{V(t,0)}(H_i)=\Gamma_{2N+2}^{V(0,0)}(H_i)+tA_i,
 \qquad 1\leq i\leq5.
\]
Thus $t^{-1}\Gamma_{2N+2}^{V(t,0)}(H_i)\to A_i$ as $t\to+\infty$.
Linear independence is open, so we may choose $t^*$ sufficiently large
that the five vectors $\Gamma_{2N+2}^{V(t^*,0)}(H_i)$ together with
$B_1,B_2$ are independent. Fix this $t^*$.

For $u>0$, replace $F$ by $u^{-1}F$ in \eqref{eq:even-five-equations}
at $V(t^*,u)$. The first equation remains equivalent to
$F\in K_N^{\rm e}$. In $y_{2N+1,b}^V(F)$ for $b=1,3$ and
$y_{2N+2,b}^V(H)$ for $b=0,2,4$, the loss of each term is one. Since $j^5V(t^*,u)=j^5V(t^*,0)$,
these observations are independent of $u$ by
Corollary~\ref{cor:loss-jet-dependence}. By
Lemma~\ref{lem:sextic-even-variation},
$\partial_u\Gamma_{2N+2}^{V(t^*,u)}(F)$ is also independent of $u$.
Thus the other two equations become
\[
 \begin{aligned}
 E_0M^bH&=-u^{-1}y_{2N+1,b}^{V(t^*,0)}(F),\qquad b=1,3,\\
 \Gamma_{2N+2}^{V(t^*,0)}(H)+\partial_u\Gamma_{2N+2}^{V(t^*,u)}(F)
   &=-u^{-1}\Gamma_{2N+2}^{V(t^*,0)}(F).
 \end{aligned}
\]
As $u\to+\infty$, the system converges to
\[
 F\in K_N^{\rm e},\qquad H\in K_{N+1}^{\rm o},\qquad
 \Gamma_{2N+2}^{V(t^*,0)}(H)+\partial_u\Gamma_{2N+2}^{V(t^*,u)}(F)=0.
\]
By the choice of $t^*$, the vectors
$\Gamma_{2N+2}^{V(t^*,0)}(H_i)$, $1\leq i\leq5$, and
$\partial_u\Gamma_{2N+2}^{V(t^*,u)}(F_k)=B_k$, $k=1,2$, are
linearly independent. Hence $F=H=0$ in the limiting system.
Since full column rank is open and $F\mapsto u^{-1}F$ is invertible,
\eqref{eq:even-five-equations} has only the trivial solution at
$j^7V(t^*,u^*)$ for every sufficiently large $u^*$.

Finally, we observe that full column rank on
$\mathcal O_{2N,v}$ implies $X\ne0$ and $Y\ne0$. Indeed, if $X=0$, set $F=0$
and take $H\in \Pp_{2N+1}^{10}$. Since $M=Y$ preserves parity in $x_1$,
$E_0MH=E_0M^3H=0$. The remaining equation is $\Gamma_{2N+2}^V(H)=0$
in $\Pp_{2N-10}^{00}$. Since
\[
 \dim \Pp_{2N+1}^{10}=N+1>N-4=\dim \Pp_{2N-10}^{00},
\]
there is a nonzero solution $(0,H)$ of \eqref{eq:even-five-equations}.
If $Y=0$, the same argument applies to $H\in \Pp_{2N+1}^{01}$, since
$M=X$ preserves parity in $x_2$.
\end{proof}

\begin{remark}
Suppose $N\geq6$ and $X,Y\ne0$. By Lemma~\ref{lem:separated-cubic-kernels},
the first two equations of \eqref{eq:even-five-equations} leave two free
parameters in $F$ and five more in $H$ for each fixed $F$.
Thus $(F,H)\mapsto\Gamma_{2N+2}^V(F+H)$ can be injective on their
solution space only if $7\leq\dim\Pp_{2N-10}^{00}=N-4$, or equivalently
$N\geq11$. The two dimensions agree at $N=11$.
\end{remark}


\bigskip

\section{Recovery with a prescribed cubic term}\label{sec:initial}

In this section,
we show that, for a generic finite jet of $V$, the cubic term
$V_3$ and the first five layers through a sufficiently large even Weyl
degree $L$ determine $j^{21}V$. To this end, we estimate the rank of
the equations $\mathcal N_L(W)=\mathcal N_L(V)$ linearized in $(V,W)$
when the two potentials first differ in some degree $4\leq d\leq21$.

\begin{theorem}\label{thm:aligned-initial-jet}
There exists an even integer $L_*\geq26$ such that for each labeled
positive nonresonant frequency pair $v$ there is a dense $G_\delta$
set $\mathcal U_v\subset\Jj_{L_*}$ of full Lebesgue measure with the
following property. For $V,W\in\mathcal V_v$ with
$j^{L_*}V\in\mathcal U_v$ and every even $L\geq L_*$,
\[
 W_3=V_3,\qquad \mathcal N_L(W)=\mathcal N_L(V)
     \quad\Longrightarrow\quad j^{L-5}W=j^{L-5}V .
\]
\end{theorem}

\begin{remark}
When no symmetry is imposed on $W$, Theorem~\ref{thm:aligned-initial-jet}
must exclude every $V$ with $V\circ g=V$ for some nonidentity
$g\in\mathcal R$. Indeed, choose $i$ with $g_i=-1$ and, for any even
$L\geq L_*$, put $P=x_i^{L-5}$ and $W=V+P$. Since $L-5$ is odd,
$P\circ g=-P$. Thus by Proposition~\ref{prop:reflection-invariance},
\[
 \B(V+tP)=\B((V+tP)\circ g)=\B(V-tP).
\]
Differentiating at $t=0$ gives $D\B_V(P)=0$. Since $L<2(L-5)-2$,
Lemma~\ref{lem:comparison} gives $\mathcal N_L(W)=\mathcal N_L(V)$.
Yet $W_3=V_3$ and $j^{L-5}W\ne j^{L-5}V$.
\end{remark}

Fix $v$ and let $V,W\in\mathcal V_v$. For a common variation $P$ of
the two potentials, by Lemma~\ref{lem:comparison} we have
\[
 D\B_W(P)-D\B_V(P)=\Pi(T_W-T_V)P .
\]

\begin{lemma}\label{lem:first-difference-normalization}
Suppose $W_2=V_2$, $j^{d-1}W=j^{d-1}V$ and
$U_d=W_d-V_d\ne0$ for some $4\leq d\leq21$.
Put $A_d=S_d(W)-S_d(V)$. Then
\[
 \bigl[\B(W)-\B(V)\bigr]_d=\Pi U_d,\qquad
 A_d=-\Lh^{-1}(1-\Pi)U_d .
\]
For every integer $k\geq3$ and every $P\in\Pp_k$,
\[
 \bigl[(T_W-T_V)P\bigr]_m=
 \begin{cases}
  0,&m<k+d-2,\\
  D_{A_d}P,&m=k+d-2.
 \end{cases}
\]
Suppose in addition that $\Pi U_d=0$ and let $r=\deg_p A_d$ be
the total degree of $A_d$ in $(p_1,p_2)$. Then $r$ is odd,
$d/2<r\leq d$, and
\(
 D_{A_d}^{[2b]}P=0\) for every $b$ with $2b+1>r$.
\end{lemma}
\begin{proof}
By Lemma~\ref{lem:parameter-dependence}, $S_m(W)=S_m(V)$ for
$3\leq m<d$. Denote the common sum of these generators by $S_{<d}$.
Subtracting the degree-$d$ normalization equations in the proof of
Theorem~\ref{prop:normalization-recursion}, we obtain
\[
 \bigl[\B(W)-\B(V)\bigr]_d
 =\bigl[e^{D_{S_{<d}}}(H_W-H_V)\bigr]_d+\Lh A_d
 =U_d+\Lh A_d,\qquad \Pi A_d=0 .
\]
Indeed, $H_W-H_V=W-V$ starts in degree $d$ and $D_{S_{<d}}$ raises
Weyl degree. Since both normal forms are resonant and $\Pi\Lh=0$,
averaging yields $\bigl[\B(W)-\B(V)\bigr]_d=\Pi U_d$. Inverting
$\Lh A_d=-(1-\Pi)U_d$ on $\ker\Pi$, we obtain
$A_d=-\Lh^{-1}(1-\Pi)U_d$.

For $P\in\Pp_k$, consider a product of $n$ normalization factors
of generator degrees $q_1,\ldots,q_n$ contributing to
$\bigl[(T_W-T_V)P\bigr]_m^{[2b]}$. Products with all $q_i<d$
cancel, so at least one $q_i\geq d$. Since every $q_i\geq3$,
by Definition~\ref{def:input-bound-loss} the total loss satisfies
\[
 \ell=m-b-k=\sum_{i=1}^n(q_i-2)-b\geq d-2+(n-1)-b.
\]
Thus $m\geq k+d-2$, with equality only for $n=1$ and $q_1=d$.
Summing over $b$, we obtain
\[
 \bigl[(T_W-T_V)P\bigr]_{k+d-2}
 =D_{S_d(W)}P-D_{S_d(V)}P=D_{A_d}P.
\]

Suppose now that $\Pi U_d=0$. Then $A_d=-\Lh^{-1}U_d\ne0$.
By Lemma~\ref{lem:highest-momentum-angular}, $r$ is odd and
$d/2<r\leq d$. Since $A_d$ is independent of $\hbar$ and $P$
depends only on $x$, each term of $D_{A_d}^{[2b]}P$ in the Moyal
formula contains a momentum derivative of $A_d$ of order $2b+1$
and hence vanishes when $2b+1>r$.
\end{proof}

Assume that the first difference $U_d$, $4\leq d\leq21$, satisfies
$\Pi U_d=0$, as holds when the classical layers agree through degree
$d$. For a polynomial $A(x,p)$ write $A_{\langle q\rangle}$ for its
homogeneous part of momentum degree $q$. Put
\[
 r=\deg_p A_d,\qquad c=\min\{4,(r-1)/2\},\qquad s=d-2c-1 .
\]
By Lemma~\ref{lem:first-difference-normalization}, $1\leq c\leq4$.
Among the five layers, $c$ is the largest quantum index for which
$D_{A_d}^{[2c]}$ can act nontrivially on position polynomials.
For $Z=V,W$, the operator $\Gamma_{n+12}^Z$ combines the observations
$y_{n+12,b}^Z$ of Weyl degrees $n+12+b$, $b=0,2,4$.
For $P\in\Pp_k$ the total loss in each observation is $n+12-k$.
We choose $k$ so that this equals the loss of $\hbar^{2c}D_{A_d}^{[2c]}$, namely
\[
 n+12-k=d-2-c,\qquad k=n+14-d+c .
\]

We use even $n\geq22$. Then $k=n+14-d+c\geq16$, and we define
\begin{equation}\label{eq:five-comparison-map}
 \Psi_{n,d}^{W,V}\colon\Pp_{n+14-d+c}\longrightarrow \Pp_n^{00},\qquad
 \Psi_{n,d}^{W,V}(P)=\Gamma_{n+12}^W(P)-\Gamma_{n+12}^V(P).
\end{equation}
Its Fischer adjoint $T_n:\Pp_n^{00}\to\Pp_k$ is defined by
\[
 \langle\Psi_{n,d}^{W,V}(P),g\rangle_x
   =\langle P,T_ng\rangle_x
 \qquad(P\in\Pp_k,\ g\in\Pp_n^{00}).
\]

The common perturbation $P\in\Pp_{n+14-d+c}$ produces the same
linear variation at $V$ and $W$ at every input bound below $n+12$.

\begin{lemma}\label{lem:earlier-comparison}
Let $n\geq22$ be even and $P\in\Pp_{n+14-d+c}$.
For $0\leq b\leq4$, $\max\{3,3b\}\leq i<n+12$ and $i+b$ even,
\[
 y_{i,b}^W(P)=y_{i,b}^V(P) .
\]
\end{lemma}
\begin{proof}
Put $k=n+14-d+c$. By definition, for $Z=V,W$ we have
\[
 y_{i,b}^Z(P)=b!\,\rho\bigl([D\B_Z(P)]_{i+b}^{[2b]}\bigr)
             =b!\,\rho\bigl([T_ZP]_{i+b}^{[2b]}\bigr).
\]
Hence, by linearity of $\rho$,
\[
 y_{i,b}^W(P)-y_{i,b}^V(P)
   =b!\,\rho\bigl([(T_W-T_V)P]_{i+b}^{[2b]}\bigr).
\]
If $i+b<n+12+c=k+d-2$, then by
Lemma~\ref{lem:first-difference-normalization} we have
$[(T_W-T_V)P]_{i+b}=0$. Thus $y_{i,b}^W(P)-y_{i,b}^V(P)$ can be nonzero only if
\(
 n+12+c\leq i+b<n+16.
\)
Since $c\geq1$ and both $n$ and $i+b$ are even, we must have
$i+b=n+14$. Hence $c\leq2$ and $b=n+14-i>2$.
It therefore suffices to prove
\[
 \bigl[(T_W-T_V)P\bigr]_{n+14}^{[2b]}=0
 \qquad(c=1,2,\quad b=3,4).
\]
If $c=2$, then $k+d-2=n+14$ and $\deg_p A_d=5$. By
Lemma~\ref{lem:first-difference-normalization}, we have
$[(T_W-T_V)P]_{n+14}^{[2b]}=D_{A_d}^{[2b]}P=0$ for $b=3,4$.

Suppose $c=1$. Then $k+d-2=n+13$ and $\deg_p A_d=3$. In Weyl degree
$n+14$ the difference of the two exponentials is
\[
 [(T_W-T_V)P]_{n+14}
 =D_{S_{d+1}(W)-S_{d+1}(V)}P
   +\tfrac12(D_{S_3}D_{A_d}+D_{A_d}D_{S_3})P .
\]
Indeed, the generators agree below degree $d$. A bracket with $S_d$
raises Weyl degree by $d-2$, leaving one degree to be supplied by
the common cubic, while a bracket with $S_{d+1}$ supplies the entire
increase $n+14-k=d-1$.

By Lemma~\ref{lem:highest-momentum-angular}, we have
$d<2\deg_p A_d=6$, hence $d+1\leq6$.
By Lemma~\ref{lem:loss-degree-bound} with $a\geq3$, a nonzero
$D_{S_m}^{[2a]}$ requires $m\geq2a+1\geq7$. Thus $D_{S_m}^{[2a]}=0$
for $3\leq m\leq6$ and $a\geq3$. The only possible positive quantum
index in $D_{S_3}$ is one, with $D_{S_3}^{[2]}=\widehat M$ and
$\widehat MP=MP$. Hence the degree-$(n+14)$ expansion has no
index-four term, and
\[
 [(T_W-T_V)P]_{n+14}^{[6]}
   =\tfrac12\bigl(\widehat M D_{A_d}^{[4]}P+D_{A_d}^{[4]}(MP)\bigr)=0 .
\]
Indeed, $P$ and $MP$ depend only on $x$, so $D_{A_d}^{[4]}$ takes five
momentum derivatives of $A_d$ on either input, whereas $\deg_p A_d=3$.
\end{proof}

\begin{proposition}\label{lem:five-layer-rank}
Suppose that $V,W$ first differ in degree $4\leq d\leq21$,
$\Pi(W_d-V_d)=0$ and $X,Y\ne0$ for their common cubic.
With $s=d-2c-1$ as above, we have
\[
 \operatorname{rank}\Psi_{n,d}^{W,V}\geq n/2+1-s
\]
for all but at most $s$ even integers $n\geq22$.
\end{proposition}
\begin{proof}
By Lemma~\ref{lem:first-difference-normalization}, $r$ is odd and
$d/2<r\leq d$, so $1\leq c\leq4$. Fix an even $n\geq22$ and
put $k=n+14-d+c$. For $b\in\{0,2,4\}$ define
\[
 \mathcal D_b:\Pp_k\longrightarrow\mathbb R[x,p]_{n+12-3b},
 \qquad
 \mathcal D_bP:=b!\,\bigl[(T_W-T_V)P\bigr]_{n+12+b}^{[2b]}.
\]
By \eqref{eq:observed-five} and the linearity of $\rho$, we have
\[
 (y_{n+12,b}^W-y_{n+12,b}^V)(P)=\rho(\mathcal D_bP)
 \qquad(P\in\Pp_k).
\]

We first determine the coefficients of degree $s$ in $\mathcal D_b$.
A product of $q$ normalization factors of generator degrees $m_i$
and quantum indices $a_i$ contributes only if
\[
 \sum_{i=1}^q(m_i-2)=n+12+b-k=d-2+b-c,\qquad
 \sum_{i=1}^q a_i=b.
\]
Thus the same differential expression defines $\mathcal D_b$ for
every $n$. Since the generators of degrees below $d$ agree, only
products with at least one $m_i\geq d$ survive subtraction.
Therefore, $(d-2)+(q-1)\leq d-2+b-c$, or $q\leq b-c+1$.
In particular, $\mathcal D_b=0$ for $b<c$.

The total loss is $\ell=d-2-c$. By Lemma~\ref{lem:loss-degree-bound},
the coefficient degree of each product is at most
\[
 \ell+q-b\leq(d-2-c)+(b-c+1)-b=s.
\]
For fixed $b$, write
\[
 \mathcal D_bP=\sum_\alpha a_\alpha(x,p)\partial_x^\alpha P,
 \qquad a_\alpha\in\mathbb R[x,p],\quad \deg_{x,p}a_\alpha\leq s,
\]
and let $a_{\alpha,s}$ be the homogeneous part of degree $s$ of
$a_\alpha$ in $(x,p)$.

Coefficient degree $s$ requires $q=b-c+1$, hence one generator
of degree $d$ and $b-c$ cubic generators. No derivative can fall
on a coefficient of another factor, since each such differentiation
lowers the coefficient degree. Thus every derivative acts on $P$.
Since $b\leq4$, by Lemma~\ref{lem:first-difference-normalization}
the factor involving $A_d$ has index at most $c$ on such inputs.
Each cubic factor has index at most one. The total index $b$ is therefore attained only
for one factor $D_{A_d}^{[2c]}$ and $b-c$ factors of $\widehat M$.
The $q$ positions of $D_{A_d}^{[2c]}$ among the copies of $\widehat M$
contribute equally in coefficient degree $s$, with total
factor $b!q/q!=b!/(b-c)!$. By the Moyal formula, for $b\geq c$,
\begin{equation}\label{eq:five-degree-s-coefficients}
 \sum_\alpha a_{\alpha,s}(x,p)\partial_x^\alpha P
 =\frac{b!}{(b-c)!}\frac{(-1)^c}{2^{2c}}
   \sum_{|\beta|=2c+1}
   \frac{\partial_p^\beta A_d(x,p)}{\beta!}\,
   \partial_x^\beta M^{b-c}P .
\end{equation}

If $\mathcal D_b\ne0$, its net degree is $n+12-3b-k=d-2-c-3b$.
Since distinct homogeneous degrees are orthogonal, the Fischer
adjoint of $\rho\mathcal D_b$ takes $\Pp_{n+12-3b}^{00}$ into $\Pp_k$.
By Lemma~\ref{lem:fischer-averaging-order}, each Fischer adjoint
$(\rho\mathcal D_b)^*$ is represented on
$\mathbb R_+^2$ by a differential operator of order at most $s$,
independent of $n$. We use the symbol convention
\[
 \sigma_s\Bigl(\sum_{|\beta|\leq s}t_\beta(x)\partial_x^\beta\Bigr)(x,z)
   =\sum_{|\beta|=s}t_\beta(x)z^\beta,\qquad z=(z_1,z_2).
\]
By \eqref{eq:averaging-fischer-adjoint} and
\eqref{eq:radial-fischer-adjoint}, for $g\in\Pp_{n+12-3b}^{00}$,
\[
 (\rho\mathcal D_b)^*g
 =\sum_\alpha x^\alpha
    \left[a_\alpha(\partial_x,\partial_p)(g\circ u)\right]_{p=0},
 \qquad u_i(x,p)=\sqrt{x_i^2+p_i^2}.
\]
Only $a_{\alpha,s}$ can produce $s$ derivatives of $g$, and then
only first derivatives of $u$ occur. Since $u(x,0)=x$ and
$Du(x,0)=(I,0)$ on $\mathbb R_+^2$, we obtain
\[
 \sigma_s\bigl((\rho\mathcal D_b)^*\bigr)(x,z)
   =\sum_\alpha x^\alpha a_{\alpha,s}(z,0).
\]
For $b\geq c$, we evaluate this sum using
\eqref{eq:five-degree-s-coefficients}, the symbol $m(x)=X(x)+Y(x)$
of $M$, and the identity
\[
 \sum_{|\beta|=2c+1}\frac{x^\beta}{\beta!}
      (\partial_p^\beta A_d)(z,0)
   =(A_d)_{\langle 2c+1\rangle}(z,x).
\]
For $b\geq c$ we have
$b!\,m(x)^{b-c}/(b-c)!=\left.\partial_\lambda^c\lambda^b\right|_{\lambda=m(x)}$.
For $b<c$ both $\mathcal D_b$ and $\partial_\lambda^c\lambda^b$ vanish.
Thus for every $b\in\{0,2,4\}$,
\[
 \sigma_s\bigl((\rho\mathcal D_b)^*\bigr)(x,z)
 =\frac{(-1)^c}{2^{2c}}(A_d)_{\langle 2c+1\rangle}(z,x)
   \left.\partial_\lambda^c\lambda^b\right|_{\lambda=m(x)} .
\]

Since $\mathcal D_0=0$ and $\Sig^*g=\Sig(x)g$, by
\eqref{eq:five-recurrence} we obtain
\[
 T_ng=Tg:=(\rho\mathcal D_4)^*g
            -2(\rho\mathcal D_2)^*\bigl(\Sig(x)g\bigr)
 \qquad(g\in\Pp_n^{00}).
\]
A derivative falling on $\Sig(x)$ leaves fewer than $s$
derivatives on $g$, hence
\[
 \begin{aligned}
 \sigma_s(T)(x,z)
   &=\sigma_s\bigl((\rho\mathcal D_4)^*\bigr)(x,z)
     -2\Sig(x)\sigma_s\bigl((\rho\mathcal D_2)^*\bigr)(x,z)\\
   &=\frac{(-1)^c}{2^{2c}}(A_d)_{\langle 2c+1\rangle}(z,x)
     \left[\partial_\lambda^c\lambda^4
       -2\Sig(x)\partial_\lambda^c\lambda^2\right]_{\lambda=m(x)} .
 \end{aligned}
\]
Since $c\geq1$, we have $\partial_\lambda^c\Tau(x)=0$. Thus, by
\eqref{eq:cubic-characteristic} with
$\mathcal P_M(\lambda,x)=\lambda^4-2\Sig(x)\lambda^2+\Tau(x)$,
\begin{equation}\label{eq:five-angular-adjoint}
 \sigma_s(T)(x,z)=\frac{(-1)^c}{2^{2c}}
 (A_d)_{\langle 2c+1\rangle}(z,x)
 (\partial_\lambda^c\mathcal P_M)(m(x),x).
\end{equation}

By Lemma~\ref{lem:highest-momentum-angular} applied to
$A_d=-\Lh^{-1}(W_d-V_d)$, we have $(A_d)_{\langle 2c+1\rangle}\ne0$
since $2c+1\leq r$. Choose $x$ with $X(x)Y(x)\ne0$. Since
$X(\gamma x)=\gamma_1X(x)$ and $Y(\gamma x)=\gamma_2Y(x)$ for
$\gamma\in\mathcal R$, we may reflect $x$ so that $X(x),Y(x)>0$.
Then
\[
 \mathcal P_M(m(x)+t,x)
   =t\bigl(t+2X(x)\bigr)\bigl(t+2Y(x)\bigr)\bigl(t+2m(x)\bigr)
\]
has a positive coefficient of $t^c$. Thus both polynomial factors
in \eqref{eq:five-angular-adjoint} are nonzero, so $T$ has
order $s$.

For $g\in\Pp_n^{00}$, $T_ng$ is a polynomial. It vanishes
identically if and only if $Tg=0$ on $\mathbb R_+^2$.
Since $\Pp_n^{00}\subseteq\Pp_n$, by
Lemma~\ref{lem:ellipse-kernel-bound} we have, for all but at most $s$
even integers $n\geq22$,
\[
 \operatorname{rank}\Psi_{n,d}^{W,V}
 =\operatorname{rank}T_n
 =\dim\Pp_n^{00}-\dim\ker T_n\geq n/2+1-s .
 \qedhere
\]
\end{proof}

We next determine how many coefficients of $V$ enter the comparison.
Fix $4\leq d\leq21$ and an even $L\geq38$, and write
$U=W-V=\sum_{i\geq d}U_i$ for any pair with $j^{d-1}W=j^{d-1}V$.
For $(k,b)$ as in Definition~\ref{def:observed-five}, by
Corollary~\ref{cor:normal-form-input-bound} the difference
\[
 B_{k+b}^{[2b]}(V+U)-B_{k+b}^{[2b]}(V)
\]
depends only on $v$, $j^kV$ and $j^kU$. For $k<d$ it vanishes.
Thus for $k+b\leq L$ it suffices to consider pairs of $L$-jets.
As in \eqref{eq:jet-space-dimension} we suppress the common quadratic term.

For fixed $v$ define
\begin{equation}\label{eq:simultaneous-comparison}
 \begin{gathered}
 \mathcal F_{d,L}\colon
 \left\{(V,W): V\in\Jj_L,\quad W-V\in\bigoplus_{i=d}^L\Pp_i\right\}
 \longrightarrow
 \bigoplus_{\substack{d\leq k,\ 0\leq b\leq4,\ 3b\leq k\\
                     k+b\leq L,\ k+b\ \mathrm{even}}}\Pp_{k-3b}^{00},\\
 \mathcal F_{d,L}(V,W)_{k,b}
   =b!\,\rho\bigl([\B(W)-\B(V)]_{k+b}^{[2b]}\bigr).
 \end{gathered}
\end{equation}
By Lemma~\ref{lem:parameter-dependence}, $\mathcal F_{d,L}$ is polynomial.
Since $\rho$ is injective on resonant polynomials,
$\mathcal F_{d,L}(V,W)=0$ is equivalent on this domain to
$\mathcal N_L(W)=\mathcal N_L(V)$.

With $v$ fixed, $(V,W-V)$ has $D_L+(D_L-D_{d-1})$ scalar coordinates.
If more than $D_L-D_{d-1}$ scalar components of $\mathcal F_{d,L}$ have
linearly independent differentials at a zero, the implicit function
theorem places all nearby zeros in a smooth manifold of dimension
less than $D_L$. By Sard's theorem, its projection onto the $V$
coordinates has measure zero in $\Jj_L$.

\begin{proposition}\label{prop:matching-variation-rank}
There exists an even integer $L_*$ such that for all even $L\geq L_*$,
$4\leq d\leq21$ and nonresonant $v$, every pair $(V,W)$ in the domain
of \eqref{eq:simultaneous-comparison} satisfying
\[
 W_d\ne V_d,\qquad \Pi(W_d-V_d)=0,\qquad X,Y\ne0
\]
also satisfies
\[
 \operatorname{rank}D_{(V,W)}\mathcal F_{d,L}>D_L .
\]
\end{proposition}
\begin{proof}
With the common quadratic term fixed, the differential is defined on
all $(P,Q)\in\Jj_L^2$ with $j^{d-1}P=j^{d-1}Q$. The hypotheses on
$(V,W)$ impose no further conditions on $(P,Q)$.
By \eqref{eq:observed-five}, differentiation of
\eqref{eq:simultaneous-comparison} along $(V+tP,W+tQ)$ yields
\[
 \bigl(D_{(V,W)}\mathcal F_{d,L}[P,Q]\bigr)_{i,b}
    =y_{i,b}^W(Q)-y_{i,b}^V(P).
\]

For $d\leq k\leq L+1$, put
\[
 \mathcal I_k=\{Z\in\operatorname{im}D_{(V,W)}\mathcal F_{d,L}:
                    Z_{i,b}=0\ \text{whenever }i<k\}.
\]
For $d\leq k\leq L$, let $\pi_k$ be the projection
\[
 \pi_k\colon\mathcal I_k\longrightarrow
 \bigoplus_{\substack{0\leq b\leq4,\ 3b\leq k\\ k+b\leq L,\ k+b\ \mathrm{even}}}
          \Pp_{k-3b}^{00},\qquad
 (\pi_k Z)_b=Z_{k,b}.
\]
The components with $i>k$ need not vanish. Since
$\ker\pi_k=\mathcal I_{k+1}$, $\mathcal I_d=\operatorname{im}D_{(V,W)}\mathcal F_{d,L}$
and $\mathcal I_{L+1}=\{0\}$, by rank--nullity we have
\begin{equation}\label{eq:rank-by-input-bound}
 \operatorname{rank}D_{(V,W)}\mathcal F_{d,L}
   =\sum_{k=d}^L(\dim\mathcal I_k-\dim\mathcal I_{k+1})
   =\sum_{k=d}^L\dim\pi_k(\mathcal I_k).
\end{equation}

For $22\leq k\leq L-4$ we have $k+b\leq L$ for every $0\leq b\leq4$.
Given $G\in\Pp_k$, we have
$j^{d-1}G=0$, so $(0,G)$ belongs to the domain of the differential.
By \eqref{eq:observation-last-input}, $y_{i,b}^W(G)=0$ for $i<k$.
Thus $D_{(V,W)}\mathcal F_{d,L}[0,G]\in\mathcal I_k$ and
\[
 \pi_k\bigl(D_{(V,W)}\mathcal F_{d,L}[0,G]\bigr)
 =\begin{cases}
  (E_0G,E_0M^2G,E_0M^4G),&k\ \text{even},\\
  (E_0MG,E_0M^3G),&k\ \text{odd}.
 \end{cases}
\]
By Lemma~\ref{lem:separated-cubic-kernels}, the kernel of this
projected map on $\Pp_k$ has dimension two for even $k$ and five for
odd $k$. Since $\dim\Pp_k=k+1$, we have $\dim\pi_k(\mathcal I_k)\geq k-4$.

Let $n$ be any even integer with $28\leq n\leq L-16$ and put $k=n+12$.
By Lemma~\ref{lem:first-difference-normalization},
$1\leq c\leq(r-1)/2\leq(d-1)/2$. Since $4\leq d\leq21$, we have
\[
 d<22\leq n+14-d+c<k\leq L-4.
\]
Thus for every $P\in\Pp_{n+14-d+c}$ the common perturbation
$(V+tP,W+tP)$ preserves both $d$-jets, so $(P,P)$ is admissible.
By Lemma~\ref{lem:earlier-comparison}, $y_{i,b}^W(P)=y_{i,b}^V(P)$
for $i<k$, whence $D_{(V,W)}\mathcal F_{d,L}[P,P]\in\mathcal I_k$.

On $\pi_k(\mathcal I_k)$ consider the linear map
\[
 (h_0,h_2,h_4)\longmapsto h_4-2\Sig h_2+\Tau h_0\in\Pp_n^{00}.
\]
Its kernel contains all the projected images of $(0,G)$ with $G\in\Pp_k$, since
by \eqref{eq:cubic-observation-recurrence}
\[
 E_0M^4G-2\Sig E_0M^2G+\Tau E_0G=0.
\]
For $(h_0,h_2,h_4)=\pi_k\bigl(D_{(V,W)}\mathcal F_{d,L}[P,P]\bigr)$
we have $h_b=y_{k,b}^W(P)-y_{k,b}^V(P)$. Since $V$ and $W$ have
the same cubic, by \eqref{eq:five-recurrence} and
\eqref{eq:five-comparison-map} we obtain
\[
 h_4-2\Sig h_2+\Tau h_0
   =\Gamma_k^W(P)-\Gamma_k^V(P)=\Psi_{n,d}^{W,V}(P).
\]
Thus the kernel has dimension at least $k-4$ and the image contains
$\operatorname{im}\Psi_{n,d}^{W,V}$. Hence
\[
 \dim\pi_k(\mathcal I_k)\geq k-4+\operatorname{rank}\Psi_{n,d}^{W,V}.
\]
Since $d\leq21$, we may retain only $22\leq k\leq L-4$ in
\eqref{eq:rank-by-input-bound}. By \eqref{eq:jet-space-dimension},
$\sum_{k=22}^{L-4}(k-4)=D_{L-4}-D_{21}-5(L-25)$. Hence
\[
 \operatorname{rank}D_{(V,W)}\mathcal F_{d,L}
 \geq D_{L-4}-D_{21}-5(L-25)
    +\sum_{\substack{28\leq n\leq L-16\\ n\ \mathrm{even}}}
       \operatorname{rank}\Psi_{n,d}^{W,V}.
\]

Fix a positive integer $A$. By Proposition~\ref{lem:five-layer-rank},
all but at most $s\leq21$ even integers $n$ in $[2(A+21),L-16]$
satisfy $\operatorname{rank}\Psi_{n,d}^{W,V}\geq n/2+1-s\geq A$.
The number of even integers in this interval divided by $L$ tends
to $1/2$. Since $A$ is arbitrary, we obtain
\[
 \frac1L\sum_{\substack{28\leq n\leq L-16\\ n\ \mathrm{even}}}
       \operatorname{rank}\Psi_{n,d}^{W,V}
 \longrightarrow+\infty
 \qquad\text{uniformly in }d,v,V,W.
\]
Since $D_L-D_{L-4}=4L-2$, the sum of the ranks exceeds
$4L-2+D_{21}+5(L-25)$ for all sufficiently large even $L$.
Thus $\operatorname{rank}D_{(V,W)}\mathcal F_{d,L}>D_L$.

In particular, this estimate applies at every zero of $\mathcal F_{d,L}$
with $W_d\ne V_d$ and $X,Y\ne0$. Indeed, the classical layers agree
through degree $d$, so by Lemma~\ref{lem:first-difference-normalization}
we have $\Pi(W_d-V_d)=[\B(W)-\B(V)]_d^{[0]}=0$.
\end{proof}

\begin{proof}[Proof of Theorem~\ref{thm:aligned-initial-jet}]
Take $L_*$ from Proposition~\ref{prop:matching-variation-rank} and fix the
frequencies $v$. By Proposition~\ref{prop:five-layer-even}, the set
\(
 \Lambda=\{j^{L_*}V\in\Jj_{L_*}:j^7V\in\mathcal O_{2N,v}
                          \text{ for every }N\geq11\}
\)
is a dense $G_\delta$ set of full measure. Indeed, the truncation to
$\Jj_7$ is a coordinate projection, so the inverse image of each
$\Jj_7\setminus\mathcal O_{2N,v}$ is closed and, by Fubini's theorem,
null. Every jet in $\Lambda$ satisfies $X,Y\ne0$.

Fix an integer $4\leq d\leq21$ and consider pairs $(V,W)$ with
\[
 V\in\Jj_{L_*},\qquad W-V\in\bigoplus_{i=d}^{L_*}\Pp_i .
\]
By Lemma~\ref{lem:parameter-dependence}, $\mathcal F_{d,L_*}(V,W)$
depends smoothly on $(V,W)$ on this domain.

At each zero of $\mathcal F_{d,L_*}$ with $W_d\ne V_d$ and $X,Y\ne0$,
by Proposition~\ref{prop:matching-variation-rank} we can select
$D_{L_*}-D_{d-1}+1$ scalar components whose differentials are
linearly independent. Denote their tuple by $F(V,W)$. Put
\[
 S_F:=\bigl\{(V,W): F(V,W)=0,\quad
 \operatorname{rank}DF(V,W)=D_{L_*}-D_{d-1}+1\bigr\}.
\]
By the implicit function theorem, each nonempty $S_F$ is a smooth
manifold of dimension
\[
 D_{L_*}+(D_{L_*}-D_{d-1})-(D_{L_*}-D_{d-1}+1)=D_{L_*}-1 .
\]
Thus every point of $S_F$ is a critical point of the projection
$\pi_F:S_F\to\Jj_{L_*}$, $\pi_F(V,W)=V$. By compact exhaustion,
$\pi_F(S_F)$ is a countable union of compact sets, each null by
Sard's theorem \cite{Sard1942} and hence nowhere dense.

The selection of independent differentials may depend on $(V,W)$.
For each $d$ the list of scalar components is finite, so only finitely
many manifolds $S_F$ and corresponding projections $\pi_F$ arise.
Taking the union over these projections, set
\[
 \mathcal E_{d,v}:=\bigcup_F\pi_F(S_F).
\]
By the rank estimate, we have
\[
 \mathcal F_{d,L_*}(V,W)=0,\quad W_d\ne V_d,\quad X,Y\ne0
 \quad\Longrightarrow\quad V\in\mathcal E_{d,v} .
\]
Denote
\[
 \mathcal U_v:=\Lambda\setminus\bigcup_{d=4}^{21}\mathcal E_{d,v}.
\]
Then $\mathcal U_v$ is a dense $G_\delta$ set of full measure in $\Jj_{L_*}$.

Let $j^{L_*}V\in\mathcal U_v$, $W_3=V_3$ and
$\mathcal N_L(W)=\mathcal N_L(V)$ for an even $L\geq L_*$. Put $U=W-V$.
By truncation, $\mathcal N_{L_*}(W)=\mathcal N_{L_*}(V)$.
If $j^{21}U\ne0$, the first degree $d$ with $U_d\ne0$ satisfies
$4\leq d\leq21$. By \eqref{eq:simultaneous-comparison},
$\mathcal F_{d,L_*}(j^{L_*}V,j^{L_*}W)=0$. Since $j^{L_*}V\in\Lambda$,
by the preceding argument $j^{L_*}V\in\mathcal E_{d,v}$. This contradicts
$j^{L_*}V\in\mathcal U_v$. Hence $j^{21}U=0$.

If $j^{k-1}U=0$ for even $22\leq k\leq L-6$, then $k+6<2k-2$ and
$k+6\leq L$, so by Lemma~\ref{lem:comparison} we have
\[
 D\mathcal N_{k+6}(V)[U]=\mathcal N_{k+6}(W)-\mathcal N_{k+6}(V)=0 .
\]
Since $j^7V\in\mathcal O_{k,v}$, Proposition~\ref{prop:five-layer-even}
yields $j^{k+1}U=0$. Induction gives $j^{L-5}U=0$.
\end{proof}

\bigskip

\section{The cubic orbit and the proof of the main theorem}\label{sec:cubic}

We now recover the cubic orbit on a common set of normalized jets
for all positive nonresonant frequency pairs.

\begin{theorem}\label{thm:cubic-orbit-recovery}
There exist an even integer $L_{\rm c}\geq16$ and a residual set
$\mathcal G_{L_{\rm c}}^{(3)}\subset\Jj_{L_{\rm c}}$ of full Lebesgue measure such that
the following holds for every labeled positive nonresonant frequency
pair $v$. If $V,W\in\mathcal V_v$ satisfy
$(V_3,\ldots,V_{L_{\rm c}})\in\mathcal G_{L_{\rm c}}^{(3)}$ and
\[
 B_{2N}^{[2a]}(W)=B_{2N}^{[2a]}(V)
 \qquad (8\leq N\leq L_{\rm c}/2,\quad 0\leq a\leq4),
\]
then $W_3=V_3\circ g$ for some $g\in \mathcal R$.
\end{theorem}

\begin{proof}
Fix a labeled positive nonresonant frequency pair $v$ and let $L\geq16$
be any even integer. As in \eqref{eq:jet-space-dimension}, we suppress
the common quadratic term. For
$I_L=\{(N,a)\in\mathbb Z^2:8\leq N\leq L/2,\ 0\leq a\leq4\}$,
define
\[
\begin{aligned}
 \mathcal F_L:\Jj_L\times\Jj_L
   &\longrightarrow\prod_{(N,a)\in I_L}\Pp_{2N-4a}^{00},\\
 \mathcal F_L(V,W)_{N,a}
   &=a!\,\rho\bigl(B_{2N}^{[2a]}(V)-B_{2N}^{[2a]}(W)\bigr).
\end{aligned}
\]
By Lemma~\ref{lem:parameter-dependence}, $\mathcal F_L$ is polynomial.
For each $(N,a)\in I_L$, both $B_{2N}^{[2a]}(V)$ and
$B_{2N}^{[2a]}(W)$ belong to the resonant space $\mathsf N_{2N}^{[2a]}$.
By Lemma~\ref{lem:averaging-position-coordinates}, we have
\[
 \Pi\bigl(\mathcal F_L(V,W)_{N,a}\bigr)
   =a!\bigl(B_{2N}^{[2a]}(V)-B_{2N}^{[2a]}(W)\bigr).
\]
Hence $\mathcal F_L(V,W)=0$ is equivalent to equality of the
selected normal-form coefficients.

We claim that $D\mathcal F_L(V,W)$ is onto whenever the four cubics
$V_3\circ g$, $g\in\mathcal R$, and $W_3$ are pairwise distinct.
Fix such a pair $(V,W)$ and give the target the sum of the Fischer
inner products. If the claim fails, choose a nonzero tuple
$u=(u_{N,a})$ orthogonal to the image of $D\mathcal F_L(V,W)$.
Varying the two jets separately, we obtain
\[
 \sum_{(N,a)\in I_L}a!\,
 \big\langle\rho\bigl([D\B_Z(P)]_{2N}^{[2a]}\bigr),u_{N,a}\big\rangle_x=0
 \qquad(P\in\Jj_L,\ Z=V,W).
\]

Choose $k=\max\{2N-a:(N,a)\in I_L,\ u_{N,a}\ne0\}$. Since
$12\leq k\leq L$, we may vary only the degree-$k$ term by taking $P\in\Pp_k$.
The summands with $2N-a<k$ vanish by Lemma~\ref{lem:input-bound},
and those with $2N-a>k$ have $u_{N,a}=0$. At $2N-a=k$ the same
lemma and $\rho\Pi f=E_0f$ for position polynomials give
$a!\,\rho([D\B_Z(P)]_{2N}^{[2a]})=E_0M_Z^aP$.
Since $u_{N,a}\in \Pp_{2N-4a}^{00}$, it is orthogonal to every
monomial removed by $E_0$. For $Z=V,W$, let $m_Z(x)$ be the polynomial
symbol obtained from $M_Z$ by replacing each $\partial_{x_i}$ with $x_i$.
The Fischer identity $(\partial_{x_i})^*h=x_ih$ gives $M_Z^*h=m_Z(x)h$
for every position polynomial $h$. Thus, with the sums over $(N,a)\in I_L$,
\[
 0=\sum_{2N-a=k}\langle E_0M_Z^aP,u_{N,a}\rangle_x
   =\Big\langle P,\sum_{2N-a=k}m_Z^a u_{N,a}\Big\rangle_x
       \qquad(P\in\Pp_k,\ Z=V,W).
\]
Nondegeneracy of the pairing on $\Pp_k$ therefore
gives $\sum_{2N-a=k}m_Z^a u_{N,a}=0$ for both $Z=V$ and $Z=W$.

At each $x\in\mathbb R^2$ define
\[
 u_x(\lambda)=\sum_{2N-a=k}u_{N,a}(x)\lambda^a .
\]
The identities for $V$ and $W$ give $u_x(m_V(x))=u_x(m_W(x))=0$.
Each coefficient $u_{N,a}$ is even in both coordinates. Hence
$u_{gx}=u_x$ for $g\in \mathcal R$, and
\[
 u_x(m_V(gx))=u_{gx}(m_V(gx))=0\qquad(g\in \mathcal R).
\]
By \eqref{eq:cubic-response-coefficients}, $Z_3\mapsto m_Z$
multiplies each cubic monomial coefficient by a nonzero constant.
It is therefore injective, and $m_{Z\circ g}(x)=m_Z(gx)$ for every $g\in \mathcal R$.
Thus the five polynomials $m_V\circ g$, $g\in\mathcal R$, and $m_W$
are pairwise distinct.

By the choice of $k$, some $u_{N,a}$ with $2N-a=k$ is nonzero.
Its product with all pairwise differences of the five cubics is
nonzero at some $x\in\mathbb R^2$. Then $u_x$ has five distinct roots
and degree at most four, so $u_x\equiv0$. Yet the coefficient of
$\lambda^a$ is $u_{N,a}(x)\ne0$ since $N=(k+a)/2$.
This contradiction proves surjectivity.

Let $t_L$ be the dimension of the target of $\mathcal F_L$.
At each Weyl degree $2N$, $8\leq N\leq L/2$, the five layers contribute
$\sum_{a=0}^4(N-2a+1)=5N-15$ scalar coefficients, while the pair
$(V_{2N-1},V_{2N})$ has $D_{2N}-D_{2N-2}=2N+(2N+1)=4N+1$ coefficients.
Since the first pair is $(V_{15},V_{16})$, we have
\[
 t_L=\sum_{N=8}^{L/2}(5N-15),\qquad
 D_L=D_{14}+\sum_{N=8}^{L/2}(D_{2N}-D_{2N-2}).
\]
Hence $t_L-D_L=\sum_{N=8}^{L/2}(N-16)-D_{14}$
tends to $+\infty$ as $L\to\infty$.
Choose an even integer $L_{\rm c}\geq16$ such that
$t_{L_{\rm c}}>D_{L_{\rm c}}+2$.

To obtain a single generic set of jets, we now let $v$ vary and
write $\mathcal F_{L_{\rm c}}(v,V,W)$ for the comparison map. Let
$\mathcal W_{L_{\rm c}}\subset\mathbb R_+^2$ be the open set of frequency pairs
satisfying $\langle v,\alpha-\beta\rangle\ne0$ for all distinct
multi-indices $\alpha,\beta$ with $|\alpha|+|\beta|\leq L_{\rm c}$.
It contains every positive nonresonant pair. By
\eqref{eq:homological-inverse} and the recursion
\eqref{eq:normalization-input}--\eqref{eq:normalization-components},
$\mathcal F_{L_{\rm c}}$ extends smoothly to $\mathcal W_{L_{\rm c}}\times\Jj_{L_{\rm c}}^2$.
The identities of Lemma~\ref{lem:input-bound} through degree $L_{\rm c}$
extend to $\mathcal W_{L_{\rm c}}$ by continuity from the dense set of
nonresonant pairs. By \eqref{eq:cubic-response-coefficients}, the
four factors multiplying the cubic coefficients are nonzero on
$\mathcal W_{L_{\rm c}}$. Thus the same rank argument applies for every
$v\in\mathcal W_{L_{\rm c}}$ whenever the five cubics are pairwise distinct.

Set
\[
 \mathcal Z_{L_{\rm c}}=
 \left\{(v,V,W)\in\mathcal W_{L_{\rm c}}\times\Jj_{L_{\rm c}}^2:
 \begin{array}{l}
  \mathcal F_{L_{\rm c}}(v,V,W)=0,\\
  W_3\notin\{V_3\circ g:g\in\mathcal R\}
 \end{array}
 \right\}.
\]
Let $\operatorname{pr}_V(v,V,W)=V$. On the subset of $\mathcal Z_{L_{\rm c}}$
where the four cubics $V_3\circ g$, $g\in\mathcal R$, are pairwise
distinct, the differential $D_{(V,W)}\mathcal F_{L_{\rm c}}(v,V,W)$ is onto
by the preceding argument. By the regular level set theorem, this
subset, if nonempty, is a smooth manifold of dimension
\[
 2+2D_{L_{\rm c}}-t_{L_{\rm c}}<D_{L_{\rm c}}.
\]
By Sard's theorem, its image under $\operatorname{pr}_V$ is null
in $\Jj_{L_{\rm c}}$. The projection of the remaining part of $\mathcal Z_{L_{\rm c}}$
is contained in the finite union of linear subspaces
\[
 \bigcup_{g\in\mathcal R\setminus\{(1,1)\}}
 \{V\in\Jj_{L_{\rm c}}:V_3\circ g=V_3\}.
\]
Each subspace is proper since every nonidentity $g\in\mathcal R$
changes the sign of at least one of $x_1^3,x_2^3$.
Hence $\operatorname{pr}_V(\mathcal Z_{L_{\rm c}})$ is null.
Since $\mathcal Z_{L_{\rm c}}$ is relatively open in the zero set of
$\mathcal F_{L_{\rm c}}$, it is locally closed and thus a countable union
of compact sets. Its projection is therefore a countable union of
compact null sets, hence meagre.

Set
\[
 \mathcal G_{L_{\rm c}}^{(3)}=\Jj_{L_{\rm c}}\setminus\operatorname{pr}_V(\mathcal Z_{L_{\rm c}}).
\]
Then $\mathcal G_{L_{\rm c}}^{(3)}$ is residual and of full Lebesgue measure.
The conclusion follows from the definition of $\mathcal Z_{L_{\rm c}}$.
\end{proof}
\bigskip

\begin{proof}[Proof of Theorem~\ref{thm:all-frequency-inverse}]
Let $L_{\rm c}$ be the cutoff in Theorem~\ref{thm:cubic-orbit-recovery}
and let $L^*=\max\{L_*,L_{\rm c}\}$, with $L_*$ as in
Theorem~\ref{thm:aligned-initial-jet}. Both cutoffs are independent
of the frequencies. For fixed $v$, set
\[
 \mathfrak G_{L^*,v}
 =\bigcap_{g\in\mathcal R}
 \left\{j^{L^*}V\in J_{L^*,v}\;\middle|\;
 \begin{aligned}
  &j^{L_{\rm c}}(V\circ g)\in\mathcal G_{L_{\rm c}}^{(3)},\\
  &j^{L_*}(V\circ g)\in\mathcal U_v
 \end{aligned}
 \right\}.
\]
For $h\in \mathcal R$, we have $(V\circ h)\circ g=V\circ(hg)$. Since
$g\mapsto hg$ permutes $\mathcal R$, the set $\mathfrak G_{L^*,v}$ is $\mathcal R$-invariant.

The proofs of Theorems~\ref{thm:cubic-orbit-recovery}
and~\ref{thm:aligned-initial-jet} construct $\mathcal G_{L_{\rm c}}^{(3)}$
and $\mathcal U_v$ by removing countably many closed null sets.
For $m\in\{L_{\rm c},L_*\}$ and $g\in \mathcal R$, the map
$j^{L^*}V\mapsto j^m(V\circ g)$ is a coordinate projection followed
by sign changes in the Taylor coefficients. The inverse image of a
closed null set is therefore closed and, by Fubini's theorem, null.
Since $\mathcal R$ is finite, the complement of $\mathfrak G_{L^*,v}$ is a
countable union of closed null sets. Hence $\mathfrak G_{L^*,v}$ is
a dense $G_\delta$ set of full Lebesgue measure.

Suppose $j^{L^*}V\in\mathfrak G_{L^*,v}$ and
$B^{[2r]}(W)=B^{[2r]}(V)$ for $0\leq r\leq4$.
The defining conditions for $g=(1,1)$ give
$j^{L_{\rm c}}V\in\mathcal G_{L_{\rm c}}^{(3)}$ and
$j^{L_*}V\in\mathcal U_v$. By Theorem~\ref{thm:cubic-orbit-recovery},
$W_3=V_3\circ g$ for some $g\in \mathcal R$. Since $g^2=1$, we have
$(W\circ g)_3=V_3$. Proposition~\ref{prop:reflection-invariance} gives
$\B(W\circ g)=\B(W)$, so $\mathcal N_L(W\circ g)=\mathcal N_L(V)$
for every even $L\geq L_*$. Theorem~\ref{thm:aligned-initial-jet} yields
\[
 j^{L-5}(W\circ g)=j^{L-5}V\qquad\text{for every even }L\geq L_*.
\]
Since $L$ is arbitrarily large, $W\circ g=V$, hence $W=V\circ g$.
\end{proof}
\bigskip

The following proofs of Theoerem \ref{thm:intro-analytic} and \ref{cor:spectral-determination} are similar to those of Theorems~1.3 and~1.4 in \cite{S}.

\begin{proof}[Proof of Theorem~\ref{thm:intro-analytic}]
Set $\mathcal G_v=(j^{L^*})^{-1}(\mathfrak G_{L^*,v})$ in $\mathcal A_v$.
By the Cauchy estimates at the origin, $j^{L^*}$ is continuous, so
$\mathcal G_v$ is a $G_\delta$ set. It is $\mathcal R$-invariant since
$j^{L^*}(V\circ g)=(j^{L^*}V)\circ g$.

The jet map $j^{L^*}:\mathcal A_v\to J_{L^*,v}$ is open. Indeed,
for $V\in\mathcal A_v$ and $Y=(Y_3,\ldots,Y_{L^*})\in\Jj_{L^*}$,
we have
\[
 j^{L^*}\left(V+\sum_{d=3}^{L^*}Y_d\right)=j^{L^*}V+Y,
\]
and $\sum_{d=3}^{L^*}Y_d\to0$ uniformly on compact subsets of
$\mathbb C^2$ as $Y\to0$. Hence, by density of $\mathfrak G_{L^*,v}$
in $J_{L^*,v}$, the set $\mathcal G_v$ is dense in $\mathcal A_v$.

If $V\in\mathcal G_v$ and $W\in\mathcal A_v$ have the same first five
QBNF layers, then by Theorem~\ref{thm:all-frequency-inverse}, $W$ and
$V\circ g$ have the same Taylor series at the origin for some
$g\in\mathcal R$. By real analyticity, $W=V\circ g$ on $\mathbb R^2$.
\end{proof}

\begin{proof}[Proof of Theorem~\ref{cor:spectral-determination}]
Set $\mathcal G_v^{\mathrm{trap}}=\mathcal G_v\cap
\mathcal A_v^{\mathrm{trap}}$. This set is an $\mathcal R$-invariant $G_\delta$ set.
For $V\in\mathcal A_v^{\mathrm{trap}}$ and
$Y=(Y_3,\ldots,Y_{L^*})\in\Jj_{L^*}$, put
\[
 V_Y(x)=V(x)+e^{-|x|^{2L^*}}\sum_{d=3}^{L^*}Y_d(x).
\]
Since $e^{-|x|^{2L^*}}=1+O(|x|^{2L^*})$ at the origin, we have
$j^{L^*}V_Y=j^{L^*}V+Y$. The perturbations $V_Y-V$ extend to entire
functions on $\mathbb C^2$ and tend to zero uniformly on compact sets
as $Y\to0$. Thus $V_Y\to V$ in $\mathcal A_v$.

By nondegeneracy at the unique minimum and compactness of
$V^{-1}([0,\varepsilon])$, we have $V(x)\geq c\min\{|x|^2,1\}$
for some $c>0$. Since
$|V_Y(x)-V(x)|\leq C\|Y\|\min\{|x|^3,1\}$, we have $V_Y\geq V/2$
for small $Y$. Thus the minimum remains unique and
$V_Y^{-1}([0,\varepsilon/2])\subset V^{-1}([0,\varepsilon])$.
Hence $V_Y\in\mathcal A_v^{\mathrm{trap}}$ for small $Y$, so
$j^{L^*}:\mathcal A_v^{\mathrm{trap}}\to J_{L^*,v}$ is open.
As in the proof of Theorem~\ref{thm:intro-analytic}, we conclude that
$\mathcal G_v^{\mathrm{trap}}$ is dense in $\mathcal A_v^{\mathrm{trap}}$.

For each fixed $N$, the first $N$ eigenvalues of both operators are
$O(\hbar)$ , hence lie in $[0,\delta]$
for small $\hbar$. Equality of the spectra there with multiplicities
thus implies equality of the semiclassical spectra. In either case,
by \cite[Theorem~1.1]{CdV09} we have $\B(V)=\B(W)$, so by
Theorem~\ref{thm:intro-analytic},
$W=V\circ g$ on $\mathbb R^2$ for some $g\in\mathcal R$.
\end{proof}

\appendix
\section{Momentum degrees and a bound on kernel dimensions}\label{app:kinetic-angular-proofs}\label{app:kinetic-invariant-proof}

For $A(x,p)=\sum_\beta a_\beta(x)p^\beta$ denote its component of
momentum degree $r$ by \[A_{\langle r\rangle}=\sum_{|\beta|=r}a_\beta(x)p^\beta.\]

\begin{lemma}\label{lem:highest-momentum-angular}
Let $d\geq3$ and let $F\in\Pp_d\setminus\{0\}$ satisfy $\Pi F=0$.
Put $A=-\Lh^{-1}F$ and $r=\deg_p A$. Then $r$ is odd,
$d/2<r\leq d$, and
\[
 \{q\geq0:A_{\langle q\rangle}\ne0\}=\{1,3,\ldots,r\}.
\]
Moreover,
\[
 A_{\langle r\rangle}=\mathsf J^{d-r}Q_{2r-d}(p),\qquad
 Q_{2r-d}\ne0,
\]
where $\mathsf J(x,p)=v_2x_1p_2-v_1x_2p_1$ is the angular momentum
of the free kinetic flow and $Q_{2r-d}$ is a homogeneous polynomial
of degree $2r-d$ in $p$.
\end{lemma}
\begin{proof}
By Lemma~\ref{lem:homological-equation}, $A$ is homogeneous of
degree $d$ and is the unique solution of $\Lh A=-F$ with $\Pi A=0$.
Since $F$ depends only on $x$ and
$\Lh=\sum_{i=1}^2 v_i(x_i\partial_{p_i}-p_i\partial_{x_i})$, we have
\[
 \Lh[-A(x,-p)]=(\Lh A)(x,-p)=-F(x).
\]
Momentum reversal conjugates $R_\theta$ to $R_{-\theta}$ in
\eqref{eq:torus-average}, so $-A(x,-p)$ also has zero average.
By uniqueness, $A(x,-p)=-A(x,p)$. Since $F\ne0$, $A\ne0$,
and its highest momentum degree $r$ is odd and at most $d$.

Suppose $A_{\langle q\rangle}=0$ for some odd $q$ with $1\leq q<r$.
Put $A_{<q}=\sum_{k=0}^{q-1}A_{\langle k\rangle}$. Since $A$ is odd in $p$
and each term of $\Lh$ changes momentum degree by one,
$\Lh A_{<q}$ has momentum degrees at most $q-1$, whereas
$\Lh(A-A_{<q})$ has momentum degrees at least $q+1$.
Comparing momentum degrees below $q$ in $\Lh A=-F(x)$, we obtain
$\Lh A_{<q}=-F(x)$. Also $\Pi A_{<q}=0$ since $A_{<q}$ is odd in $p$.
By uniqueness, $A_{<q}=A$, contradicting $q<r$.

Put $H=A_{\langle r\rangle}$ and $s=d-r$. Then $H$ is homogeneous
of degree $s$ in $x$ and of degree $r$ in $p$. Since
$x_i\partial_{p_i}$ lowers momentum degree, the equation
$\Lh A=-F(x)$ in momentum degree $r+1$ reads
\[
 (\Lh A)_{\langle r+1\rangle}
     =-\sum_{i=1}^2 v_ip_i\partial_{x_i}H=0.
\]
Thus $H$ is constant on the trajectory $(y,p)$ of the kinetic Hamiltonian
$\tfrac12\sum_i v_ip_i^2$, where $y=x+t(v_1p_1,v_2p_2)$.
For $p_2\ne0$, this line in the position plane has equation
$\langle p,J(y)\rangle=\mathsf J(x,p)$, with $J(y)=(-v_1y_2,v_2y_1)$.
It meets $y_2=0$ at $y_1=\mathsf J(x,p)/(v_2p_2)$. By homogeneity of $H$ in $x$,
\[
 (v_2p_2)^s H(x,p)=c(p)\mathsf J^s,\qquad c(p)=H((1,0),p).
\]

Both sides are polynomials, so this identity holds for every $p$.
Setting $x=(0,1)$ gives $(v_2p_2)^s H((0,1),p)=(-v_1p_1)^s c(p)$.
Since $p_1$ and $p_2$ are relatively prime, $c(p)=(v_2p_2)^s Q(p)$
for a polynomial $Q$. Hence $H=\mathsf J^s Q(p)$. As $H\ne0$
and $\mathsf J$ has momentum degree one, $Q$ is nonzero and
homogeneous of degree $r-s=2r-d$. Thus $r\geq d/2$.

Suppose $d=2r$. Then $A_{\langle r\rangle}=a\mathsf J^r$ for some
$a\ne0$, and $r\geq3$ since $d\geq3$ and $r$ is odd.
Put $w_i=v_ip_i$, so that $\mathsf J=x_1w_2-x_2w_1$. We have
\[
 \Lh=\sum_{i=1}^2v_i^2x_i\partial_{w_i}-w\cdot\nabla_x,\qquad
 \Lh\mathsf J=(v_2^2-v_1^2)x_1x_2.
\]
Since $r-1>0$, the component of degree $r-1$ in $w$ of
$\Lh A=-F(x)$ satisfies
\[
 (w\cdot\nabla_x)A_{\langle r-2\rangle}
    =ar(v_2^2-v_1^2)x_1x_2\mathsf J^{r-1}.
\]
For the Fischer inner product in $(x,w)$,
\[
 (w\cdot\nabla_x)^*=x\cdot\nabla_w,\qquad
 (x\cdot\nabla_w)(x_1x_2\mathsf J^{r-1})=0.
\]
Taking the inner product of the equation for $A_{\langle r-2\rangle}$
with $x_1x_2\mathsf J^{r-1}$, we obtain
\[
 0=ar(v_2^2-v_1^2)\|x_1x_2\mathsf J^{r-1}\|^2.
\]
This contradicts $a\ne0$ and $v_1^2\ne v_2^2$. Hence $r>d/2$.
\end{proof}

\begin{lemma}\label{lem:mixed-generators}
Let $\{i,k\}=\{1,2\}$. For $q=4,5$, let $A_q^{(i)}$ be the
real phase-space polynomial satisfying
\[
 \Lh A_q^{(i)}=-x_i^q x_k,\qquad \Pi A_q^{(i)}=0.
\]
Then $\deg_p A_4^{(i)}=\deg_p A_5^{(i)}=5$ and
\[
 (A_4^{(i)})_{\langle5\rangle}=\kappa_i p_i^4p_k,
 \qquad
 (A_5^{(i)})_{\langle5\rangle}=\nu_i\mathsf J p_i^4,
\]
where $\kappa_i,\nu_i$ are nonzero real constants depending only
on $v_1,v_2$.
\end{lemma}
\begin{proof}
Since $x_i^q x_k$ is odd in $x_k$, its oscillator average is zero.
Lemma~\ref{lem:homological-equation} therefore gives a unique real
solution $A_q^{(i)}=-\Lh^{-1}(x_i^q x_k)$ with zero average.
The diagonal formula \eqref{eq:homological-inverse} preserves
the total degree in each oscillator pair. Thus $A_q^{(i)}$ is
homogeneous of degree $q$ in $(x_i,p_i)$ and degree one in
$(x_k,p_k)$.

Fix $q\in\{4,5\}$ and put $r=\deg_p A_q^{(i)}$.
Lemma~\ref{lem:highest-momentum-angular}, applied to $x_i^q x_k$,
gives an odd integer $r\leq q+1$ and a nonzero real polynomial
$Q(p)$ such that
\[
 (A_q^{(i)})_{\langle r\rangle}=\mathsf J^{q+1-r}Q(p).
\]
The polynomial $\mathsf J$ has degree one in each oscillator pair.
Thus $\mathsf J^{q+1-r}Q(p)$ has degree
$q+1-r+\deg_{p_k}Q$ in $(x_k,p_k)$, whereas
$(A_q^{(i)})_{\langle r\rangle}$ has degree one in $(x_k,p_k)$.
It follows that
\[
 q+1-r+\deg_{p_k}Q=1,\qquad 0\leq q+1-r\leq1.
\]
Hence $q\leq r\leq q+1$. For $q=4$ and $q=5$, the only odd
integer in the respective interval is $r=5$.

For $q=4$, the highest component is $Q(p)$ itself. It is
homogeneous of degree $4$ in $p_i$ and degree $1$ in $p_k$, so
$Q(p)=\kappa_i p_i^4p_k$.
For $q=5$, the highest component is $\mathsf JQ(p)$.
Since $A_5^{(i)}$ has degrees $5,1$ in the two oscillator pairs
and $\mathsf J$ has degrees $1,1$, the polynomial $Q(p)$ is
homogeneous of degree $4$ in $p_i$ and independent of $p_k$.
Thus $Q(p)=\nu_i p_i^4$.
Both constants are nonzero because the corresponding $Q$ is nonzero.
Their dependence only on $v_1,v_2$ follows from
$A_q^{(i)}=-\Lh^{-1}(x_i^q x_k)$.
\end{proof}

\begin{lemma}
\label{lem:ellipse-kernel-bound}
Let $T=\sum_{|\alpha|\leq s}a_\alpha(x)\partial_x^\alpha$ be a nonzero
differential operator of order $s\geq0$ on $\mathbb R_+^2$, with
$a_\alpha\in C^\infty(\mathbb R_+^2)$. Then for all but at most $s$
integers $n\geq0$,
\[
 \dim\{g\in\Pp_n:Tg=0\text{ on }\mathbb R_+^2\}\leq s .
\]
\end{lemma}
\begin{proof}
Choose $x^0\in\mathbb R_+^2$ at which some coefficient
$a_\alpha$ with $|\alpha|=s$ is nonzero.
The radial field $x\cdot\nabla=x_1\partial_{x_1}+x_2\partial_{x_2}$ and the angular field
$J^*=v_2x_2\partial_1-v_1x_1\partial_2$ commute. At each $x\ne0$
their coefficient vectors form a basis, since
\[
 \det\begin{pmatrix}
 x_1&x_2\\ v_2x_2&-v_1x_1
 \end{pmatrix}
 =-v_1x_1^2-v_2x_2^2<0.
\]
Writing the coordinate derivatives in this basis and applying the
product rule gives, near $x^0$,
\[
 T=\sum_{i+k\leq s}b_{ik}(x)(J^*)^k(x\cdot\nabla)^i .
\]
The coefficients $b_{ik}$ are smooth there, and
$b_{s-k,k}(x^0)\ne0$ for some $k$, since $T$ has order $s$ at $x^0$.

Let $x(t)$ be the integral curve of $J^*$ with $x(0)=x^0$.
For $|t|$ sufficiently small, $x(t)$ lies in $\mathbb R_+^2$ on the ellipse
$v_1x_1^2+v_2x_2^2=v_1(x_1^0)^2+v_2(x_2^0)^2$.
For $g\in\Pp_n$ write $f(t)=g(x(t))$. By homogeneity,
$(x\cdot\nabla)g=ng$, while $((J^*)^k g)(x(t))=f^{(k)}(t)$. Hence
\[
 (Tg)(x(t))
   =\sum_{k=0}^s\left(\sum_{i=0}^{s-k}b_{ik}(x(t))n^i\right)f^{(k)}(t).
\]
Fix $k$ with $b_{s-k,k}(x^0)\ne0$. At $t=0$ the coefficient of
$f^{(k)}$ is a polynomial in $n$ of degree $s-k$ and has at most
$s-k$ integer roots. For every other $n$, the equation $Tg=0$
restricts to a nonzero linear ordinary differential equation of order
at most $s$ on the ellipse arc. On a subarc where its leading
coefficient does not vanish, a solution is determined by at most $s$
initial values. An equation of order zero forces $f=0$ on that subarc.

If $f$ vanishes on this subarc, then $g(u x(t))=u^n f(t)=0$ for $u>0$.
Since $x(t)$ and $\dot x(t)$ are independent, the positive dilates of
the subarc contain a nonempty open subset of $\mathbb R_+^2$.
Hence the polynomial $g$ vanishes identically on $\mathbb R^2$.
Restriction to the subarc thus embeds
$\{g\in\Pp_n:Tg=0\text{ on }\mathbb R_+^2\}$ in the solution space
of the ordinary differential equation, which has dimension at most $s$.
\end{proof}

\section{Fischer adjoints}\label{app:fischer-adjoints}

The Fischer adjoint of a constant-coefficient differential operator
is multiplication by its polynomial symbol. We use this identity
in Section~\ref{sec:first-block}. For the rank estimate in
Proposition~\ref{lem:five-layer-rank} we also need the adjoint of
$F\mapsto\rho(\mathcal D F)$ on position polynomials $F$. If the
coefficients of $\mathcal D$ are polynomials of degree at most $h$,
Lemma~\ref{lem:fischer-averaging-order} represents this adjoint on
$\mathbb R_+^2$ by a differential operator of order at most $h$.

\begin{definition}\label{def:fischer-product}
For $u=(u_1,\ldots,u_q)$ write $u^\alpha=\prod_{i=1}^q u_i^{\alpha_i}$.
The \emph{Fischer product} of real polynomials $F=\sum_\alpha F_\alpha u^\alpha$
and $H=\sum_\alpha H_\alpha u^\alpha$ is
\[
 \langle F,H\rangle_u
   =\sum_{\alpha\in\mathbb Z_{\geq0}^q}\alpha!\,F_\alpha H_\alpha,
 \qquad \alpha!=\prod_{i=1}^q\alpha_i!.
\]
For position variables $x=(x_1,x_2)$ and momentum variables $p=(p_1,p_2)$,
this gives
\[
 \begin{aligned}
 \langle x^\alpha,x^\gamma\rangle_x
   &=\alpha!\,\delta_{\alpha\gamma},\\
 \langle x^\alpha p^\beta,x^\gamma p^\eta\rangle_{x,p}
   &=\alpha!\,\beta!\,\delta_{\alpha\gamma}\delta_{\beta\eta}.
 \end{aligned}
\]
\end{definition}

\begin{definition}\label{def:polynomial-symbol}
The \emph{polynomial symbol} of a constant-coefficient differential operator
$A=\sum_\alpha a_\alpha\partial_u^\alpha$ on $\mathbb R[u]$ is
\[
 A(u)=\sum_\alpha a_\alpha u^\alpha .
\]
The sum is finite and $a_\alpha\in\mathbb R$. Conversely, $a(\partial_u)$
denotes the constant-coefficient operator with polynomial symbol $a(u)$.
\end{definition}

For a differential operator $A$ with polynomial coefficients on $\mathbb R[u]$,
its Fischer adjoint $A^*$ is characterized by
\[
 \langle AF,H\rangle_u=\langle F,A^*H\rangle_u
 \qquad(F,H\in\mathbb R[u]).
\]
Since $(\partial_u^\alpha u^\beta)(0)=\alpha!\,\delta_{\alpha\beta}$,
we have $\langle F,H\rangle_u=(F(\partial_u)H)(0)$. Applying this identity
to $u_iF$ gives $\langle u_iF,H\rangle_u=\langle F,\partial_{u_i}H\rangle_u$.
Thus $u_i^*=\partial_{u_i}$ and $(\partial_{u_i})^*=u_i$, where $u_i$
acts by multiplication. For $A$ as in Definition~\ref{def:polynomial-symbol},
\[
 \langle AF,H\rangle_u
   =\sum_\alpha a_\alpha\langle F,u^\alpha H\rangle_u
   =\langle F,A(u)H\rangle_u .
\]
Hence $A^*H=A(u)H$.

Let $E_0$ be the projection of $\mathbb R[x]$ onto the position polynomials
even in each coordinate, and let $\Pi$ be the oscillator average
in \eqref{eq:torus-average}. By Lemma~\ref{lem:averaging-position-coordinates},
normalized averaging assigns to $F\in\mathbb R[x,p]$ the unique polynomial
$\rho F\in\mathbb R[x_1^2,x_2^2]$ satisfying $\Pi(\rho F)=\Pi F$.
Since $\rho$ preserves homogeneous degree, its Fischer adjoint
$\rho^*:\mathbb R[x_1^2,x_2^2]\to\mathbb R[x,p]$ is determined on each
homogeneous component by
\[
 \langle\rho F,g\rangle_x=\langle F,\rho^*g\rangle_{x,p}
 \qquad(F\in\mathbb R[x,p],\ g\in\mathbb R[x_1^2,x_2^2]).
\]

\begin{lemma}\label{lem:fischer-basic-identities}
For $f\in\mathbb R[x]$ and $H\in\mathbb R[x,p]$,
\[
 \langle f,H\rangle_{x,p}=\langle f,H|_{p=0}\rangle_x .
\]
For an even--even polynomial $g(x)=\widetilde g(x_1^2,x_2^2)$, we have $E_0^*g=g$ and
\begin{equation}\label{eq:radial-fischer-adjoint}
 (\rho^*g)(x,p)=\widetilde g(\Omega_1,\Omega_2),\qquad \Omega_i=x_i^2+p_i^2 .
\end{equation}
\end{lemma}
\begin{proof}
In the product with $f(x)$, the only monomials of $H$ that contribute
have momentum exponent zero. Likewise, orthogonality of distinct
monomials gives $\langle E_0f,g\rangle_x=\langle f,g\rangle_x$ for
every even--even $g$, so $E_0^*g=g$.

Write $u=(x,p)$ and $u'=R_\theta u$ for the oscillator rotations
in \eqref{eq:torus-average}. In the primed coordinates the chain rule
gives $\partial_u=R_\theta^{\mathsf T}\partial_{u'}$. Since
$R_\theta R_\theta^{\mathsf T}=I$, the differential formula for the
Fischer product gives
\[
 \begin{aligned}
 \langle F\circ R_\theta,H\circ R_\theta\rangle_{x,p}
   &=\left.F(R_\theta\partial_u)H(R_\theta u)\right|_{u=0}\\
   &=\left.F(\partial_{u'})H(u')\right|_{u'=0}
    =\langle F,H\rangle_{x,p}.
 \end{aligned}
\]
Take $H=\widetilde g(\Omega_1,\Omega_2)$. Each rotation fixes $H$, so averaging
over $\theta$ gives $\langle\Pi F,H\rangle_{x,p}=\langle F,H\rangle_{x,p}$.
Applying this identity to $F$ and to $\rho F$, and using $H|_{p=0}=g$, gives
\[
 \begin{aligned}
 \langle F,H\rangle_{x,p}
  &=\langle\Pi F,H\rangle_{x,p}=\langle\Pi(\rho F),H\rangle_{x,p}\\
  &=\langle\rho F,H\rangle_{x,p}=\langle\rho F,g\rangle_x .
 \end{aligned}
\]
Thus $\rho^*g=H$.
\end{proof}

\begin{lemma}\label{lem:fischer-averaging-order}
Let $\mathcal D$ be a differential operator on $\mathbb R[x,p]$ with
polynomial coefficients of total degree at most $h$. Its Fischer adjoint
$\mathcal D^*$ has polynomial coefficients and differential order at most $h$.
The map $f\mapsto\rho(\mathcal Df)$ from $\mathbb R[x]$ to
$\mathbb R[x_1^2,x_2^2]$ has Fischer adjoint
\begin{equation}\label{eq:averaging-fischer-adjoint}
 \mathbb R[x_1^2,x_2^2]\longrightarrow\mathbb R[x],\qquad
 g\longmapsto\left.\mathcal D^*(\rho^*g)\right|_{p=0}.
\end{equation}
On the positive quadrant $\mathbb R_+^2$, the map in
\eqref{eq:averaging-fischer-adjoint} is represented by a differential
operator of order at most $h$ with smooth coefficients.
\end{lemma}
\begin{proof}
Write $\mathcal D$ with its derivatives on the right. Reversing the order
of the factors under the Fischer adjoint gives
\[
 \mathcal D=\sum_{\gamma,\eta} a_{\gamma,\eta}(x,p)
                   \partial_x^\gamma\partial_p^\eta,\qquad
 \mathcal D^*=\sum_{\gamma,\eta} x^\gamma p^\eta\,
                   a_{\gamma,\eta}(\partial_x,\partial_p).
\]
Each $a_{\gamma,\eta}(\partial_x,\partial_p)$ differentiates at most $h$
times. For a position polynomial $f$ and an even--even polynomial $g$,
Lemma~\ref{lem:fischer-basic-identities} gives
\[
 \begin{aligned}
 \langle\rho(\mathcal Df),g\rangle_x
   &=\langle\mathcal Df,\rho^*g\rangle_{x,p}
    =\langle f,\mathcal D^*(\rho^*g)\rangle_{x,p}\\
   &=\big\langle f,\left.\mathcal D^*(\rho^*g)\right|_{p=0}\big\rangle_x .
 \end{aligned}
\]

Put $r_i(x,p)=\sqrt{x_i^2+p_i^2}$ and $r=(r_1,r_2)$. By
\eqref{eq:radial-fischer-adjoint}, $\rho^*g=g\circ r$. For $x\in\mathbb R_+^2$,
$r$ is smooth near $(x,0)$ and $r(x,0)=x$. Differentiating in any coordinate
$u_i$ of $(x,p)$ gives
\[
 \partial_{u_i}\!\left[a\,(\partial^\alpha g)(r)\right]
 =(\partial_{u_i}a)(\partial^\alpha g)(r)
  +a\sum_{k=1}^2(\partial_{u_i}r_k)(\partial_k\partial^\alpha g)(r)
\]
for every smooth $a(x,p)$. Starting with $a=1$ and $\alpha=0$, each
differentiation adds at most one derivative of $g$. Applying $\mathcal D^*$
and evaluating at $p=0$ therefore gives
\[
 \left.\mathcal D^*(\rho^*g)\right|_{p=0}
   =\sum_{|\alpha|\leq h}c_\alpha(x)\,\partial^\alpha g(x),
 \qquad c_\alpha\in C^\infty(\mathbb R_+^2).
\]
\end{proof}

\section*{AI disclosure}
The author completed this manuscript through discussion with OpenAI's Codex. The discussions helped the author draft and check
parts of the proofs, particularly the rank estimates in
Section~\ref{sec:initial}.
The author takes full responsibility for the mathematical content of
this paper.

\phantomsection


\addcontentsline{toc}{section}{References}
\begin{thebibliography}{DSKW17}
\bibitem[Borg46]{Borg46} G. Borg, \emph{Eine Umkehrung der Sturm--Liouvilleschen Eigenwertaufgabe: Bestimmung der Differentialgleichung durch die Eigenwerte}, Acta Math. \textbf{78} (1946), 1--96.
\bibitem[CSW99]{CSW99} A. Cannas da Silva and A. Weinstein, \emph{Geometric Models for Noncommutative Algebras}, Berkeley Mathematics Lecture Notes, vol.~10, American Mathematical Society, Providence, RI, 1999.
\bibitem[CVN08]{CVN08} L. Charles and S. V{\~u} Ng{\d{o}}c, \emph{Spectral asymptotics via the semiclassical Birkhoff normal form}, Duke Math. J. \textbf{143} (2008), no.~3, 463--511.
\bibitem[CdV09]{CdV09} Y. Colin de Verdi\`ere, \emph{The semi-classical spectrum and the Birkhoff normal form}, \href{https://arxiv.org/abs/0902.2470}{arXiv:0902.2470}, 2009.
\bibitem[CdV11]{CdV11} Y. Colin de Verdi\`ere, \emph{A semi-classical inverse problem II: reconstruction of the potential}, in \emph{Geometric Aspects of Analysis and Mechanics}, Progress in Mathematics, vol.~292, Birkh\"auser, Boston, 2011, 97--119.
\bibitem[CdVG11]{CdVG} Y. Colin de Verdi\`ere and V. Guillemin, \emph{A semi-classical inverse problem I: Taylor expansions}, in \emph{Geometric Aspects of Analysis and Mechanics}, Progress in Mathematics \textbf{292}, Birkh\"auser, 2011, 81--95. \href{https://arxiv.org/abs/0802.1605}{arXiv:0802.1605}.
\bibitem[DSKW17]{DSKW17} J. De Simoi, V. Kaloshin, and Q. Wei, \emph{Dynamical spectral rigidity among $\mathbb Z_2$-symmetric strictly convex domains close to a circle} (Appendix~B coauthored with H. Hezari), Ann. of Math. (2) \textbf{186} (2017), no.~1, 277--314.
\bibitem[GH12]{GH12} V. Guillemin and H. Hezari, \emph{A Fulling--Kuchment theorem for the 1D harmonic oscillator}, Inverse Problems \textbf{28} (2012), no.~4, 045009, 9~pp.
\bibitem[GPU07]{GPU} V. Guillemin, T. Paul, and A. Uribe, \emph{``Bottom of the well'' semi-classical trace invariants}, Math. Res. Lett. \textbf{14} (2007), no.~4, 711--719. \href{https://arxiv.org/abs/math/0608617}{arXiv:math/0608617}.
\bibitem[GU07]{GU} V. Guillemin and A. Uribe, \emph{Some inverse spectral results for semi-classical Schr\"odinger operators}, Math. Res. Lett. \textbf{14} (2007), no.~4, 623--632. \href{https://arxiv.org/abs/math/0509290}{arXiv:math/0509290}.
\bibitem[GU11]{GU11} V. Guillemin and A. Uribe, \emph{Some inverse spectral results for the two-dimensional Schr\"odinger operator}, in \emph{Geometry and Analysis, No.~1}, Advanced Lectures in Mathematics, vol.~17, International Press, Somerville, MA, 2011, 319--328.
\bibitem[GW12]{GW12} V. Guillemin and Z. Wang, \emph{Semiclassical spectral invariants for Schr\"odinger operators}, J. Differential Geom. \textbf{91} (2012), no.~1, 103--128.
\bibitem[HP16]{HP16} C. H\'eriveaux and T. Paul, \emph{Recovering the Hamiltonian from spectral data}, Trans. Amer. Math. Soc. \textbf{368} (2016), no.~10, 7239--7279. \href{https://doi.org/10.1090/tran/6566}{DOI}.
\bibitem[Hez09]{Hez09} H. Hezari, \emph{Inverse spectral problems for Schr\"odinger operators}, Comm. Math. Phys. \textbf{288} (2009), no.~3, 1061--1088.
\bibitem[HZ22]{HZ22} H. Hezari and S. Zelditch, \emph{One can hear the shape of ellipses of small eccentricity}, Ann. of Math. (2) \textbf{196} (2022), no.~3, 1083--1134.
\bibitem[ISZ02]{ISZ02} A. Iantchenko, J. Sj\"ostrand, and M. Zworski, \emph{Birkhoff normal forms in semi-classical inverse problems}, Math. Res. Lett. \textbf{9} (2002), no.~2--3, 337--362.
\bibitem[Kac66]{Kac66} M. Kac, \emph{Can one hear the shape of a drum?}, Amer. Math. Monthly \textbf{73} (1966), no.~4, part~II, 1--23.
\bibitem[KM90]{KM90} A. Kriegl and P. W. Michor, \emph{The convenient setting for real analytic mappings}, Acta Math. \textbf{165} (1990), 105--159.
\bibitem[Lev49]{Lev49} N. Levinson, \emph{The inverse Sturm--Liouville problem}, Mat. Tidsskr. B (1949), 25--30.
\bibitem[Mar52]{Mar52} V. A. Marchenko, \emph{Some questions of the theory of one-dimensional linear differential operators of the second order. I}, Trudy Moskov. Mat. Obshch. \textbf{1} (1952), 327--420 (Russian).
\bibitem[Otal90]{Otal90} J.-P. Otal, \emph{Le spectre marqu\'e des longueurs des surfaces \`a courbure n\'egative}, Ann. of Math. (2) \textbf{131} (1990), no.~1, 151--162.
\bibitem[Sard42]{Sard1942} A.~Sard, \emph{The measure of the critical values of differentiable maps}, Bull. Amer. Math. Soc. \textbf{48} (1942), 883--890. \href{https://doi.org/10.1090/S0002-9904-1942-07811-6}{DOI}.
\bibitem[VuN06]{VuN06} S. V{\~u} Ng{\d{o}}c, \emph{The quantum Birkhoff normal form and spectral asymptotics}, Journ\'ees \'Equations aux d\'eriv\'ees partielles (2006), Expos\'e no.~10, 12~pp.
\bibitem[Wang24]{Wang24} K. Wang, \emph{Inverse spectral problem of semiclassical Schr\"odinger operators}, Master's thesis, Capital Normal University, China, 2024.
\bibitem[Wang26]{Wang26} K. Wang, \emph{An inverse theorem for partially symmetric two-dimensional semiclassical Schr\"odinger operators}, \href{https://arxiv.org/abs/2608.04796}{arXiv:2608.04796}, 2026.
\bibitem[Wei26]{S} Q. Wei, \emph{Generic spectral determination of semiclassical Schr\"odinger operators with $\mathbb Z_2$-symmetry}, \href{https://arxiv.org/abs/2608.11111}{arXiv:2608.11111}, 2026.
\bibitem[West23]{West23} M. West, \emph{A pair of non-isometric potentials with the same semiclassical invariants}, J. Math. Phys. \textbf{64} (2023), no.~11, 112103.
\bibitem[Zel09]{Zel09} S. Zelditch, \emph{Inverse spectral problem for analytic domains, II: $\mathbb Z_2$-symmetric domains}, Ann. of Math. (2) \textbf{170} (2009), no.~1, 205--269.
\bibitem[Zel14]{Zel14} S. Zelditch, \emph{Survey on the inverse spectral problem}, Notices of the International Congress of Chinese Mathematicians \textbf{2} (2014), no.~2, 1--20.
\bibitem[Zwo12]{Zwo12} M. Zworski, \emph{Semiclassical Analysis}, Graduate Studies in Mathematics, vol.~138, American Mathematical Society, Providence, RI, 2012.
\end{thebibliography}
\end{document}